\documentclass[12pt,reqno]{amsart} 
\usepackage{amsmath, mathtools}
\usepackage{mathrsfs} 
\usepackage{amsthm}
\usepackage{amssymb}
\usepackage{amscd,stmaryrd}
\usepackage{dirtytalk} 
\usepackage{parskip}
\usepackage{bbm}
\usepackage[english]{babel}
\usepackage[a4paper,margin = 1in]{geometry}
\usepackage{eurosym}
\usepackage{amsthm}
\usepackage{enumitem}
\usepackage{array}
\usepackage{url}
\usepackage{hyperref} 
\hypersetup{
	colorlinks=true,
	linkcolor=red,
	filecolor=magenta,      
	urlcolor=cyan,
	citecolor=blue
}
\usepackage{color}
\usepackage[dvipsnames]{xcolor}
\usepackage{textcase}
\usepackage{appendix}
\usepackage{tikz-cd}
\usepackage{tikz}
\usetikzlibrary{arrows.meta}

\newcommand{\eHK}{e_\text{HK}}
\newcommand{\Spec}{\operatorname{Spec}}

\newcommand{\q}{\mathfrak{q}}
\newcommand{\p}{\mathfrak{p}}
\newcommand{\n}{\mathfrak{n}}
\newcommand{\m}{\mathfrak{m}}

\newcommand{\HK}{\operatorname{HK}}
\newcommand{\FS}{\operatorname{FS}}

\newcommand{\qandq}{\quad\text{and}\quad}

\newcommand{\rank}{\operatorname{rank}}

\newcommand{\height}{\operatorname{height}}

\newtheorem{theorem}{Theorem}[section]

\newtheorem{definition}[theorem]{Definition}
\newtheorem*{notation}{Notation}
\newtheorem*{setting}{Setting}

\newtheorem{corollary}[theorem]{Corollary}
\newtheorem{lemma}[theorem]{Lemma}
\newtheorem{proposition}[theorem]{Proposition}
\newtheorem{conjecture}[theorem]{Conjecture}

\newtheoremstyle{example}{10pt}{10pt}{}{}{\bfseries}{.}{.5em}{}
\theoremstyle{example}
\newtheorem{example}[theorem]{Example}

\theoremstyle{remark}
\newtheorem{remark}[theorem]{Remark}

\title{Bounds for $F$-invariants via essential deformations}
\author{Joel Castillo-Rey and Benjamin Mudrak}
\address{}
\email{}
\date{}

\begin{document}
\begin{abstract}
    We obtain $F$-invariant inequalities from well-known deformation-theory arguments for complete intersections, ADE singularities, determinantal ideals, and licci ideals. These inequalities are obtained by exploiting the compatibility of these $F$-invariants with localization, deformations, and invariance under flat extensions whose closed fibers are fields. We show that complete intersections satisfy the Watanabe-Yoshida conjecture for $F$-signature and prove dense semi-continuity of the $F$-signature and the $h$-function along families of the form $f+th$. The bounds obtained for the Hilbert–Kunz multiplicities of licci and determinantal ideals imply the conjecture in these cases. We then introduce a criterion that implies the conjecture for many even linkage classes.
\end{abstract}
\maketitle
\section{Introduction}
The Watanabe-Yoshida conjecture \cite{WY05} is a well-known problem in positive characteristic local algebra. It posits that the $d$-dimensional $A_1$ singularity uniquely attains the smallest Hilbert-Kunz multiplicity among all (formally unmixed) nonregular local rings of characteristic $p$ and dimension $d\geq 2$.

The conjecture has been settled in some cases, including complete intersections \cite{enescushimomotoDenseUpperSemicontinuity2005,castilloreyStrong2025}; local rings of dimension 2 through $7$ \cite{WY01,WY05,enescushimomotoDenseUpperSemicontinuity2005,aberbachenescu2013,coxsteibaberbach2024,castilloreyStrong2025}; Hilbert-Samuel multiplicity at most $5$, and Cohen-Macaulay ideals of minimal multiplicity \cite{aberbachenescu2013}. 

Arguably, the statement of the conjecture is informed by the classical deformation theory fact that complete intersections deform to the $A_1$ singularity, and deformations should not be expected to \say{worsen} a numerical invariant of the singularity. The two main approaches to the complete intersection case of the conjecture follow this classical argument: Enescu and Shimomoto's in \cite{enescushimomotoDenseUpperSemicontinuity2005} via dense upper semicontinuity of the Hilbert–Kunz multiplicity, and I. Aberbach and C. Ciupercă's, which was communicated to the first author by Ian Aberbach.

Inspired by their approach, we isolate the three elementary properties that a numerical invariant must satisfy to be compatible with these kinds of adjacencies: compatibility with localization, compatibility with deformations, and invariance under flat extensions whose closed fiber is a field—see Definition \ref{def:numerical_invariant}. 

Classical invariants of a local ring such as Hilbert–Samuel multiplicity, the Cohen–Macaulay type, and the complete intersection defect are examples of numerical invariants with these three properties under the due assumptions. Most interestingly, several $F$-invariants also enjoy these properties: the Hilbert–Kunz multiplicity, the $F$-signature, the $F$-pure threshold, and the $h$-function.

Hence, isolating these three properties allows us to translate basic deformation-theory questions into inequalities of these numerical invariants, even though some of these lack a good theory of semicontinuity on families.

In this work, we model four well-known \say{deformations} in terms of these three movements one can do on a singularity, which automatically yields the corresponding inequalities for any such numerical invariant:
\begin{enumerate}
    \item Adjacency of complete intersections to the $A_1$ and $A_2$ singularities (Section \ref{subsec:adjacency_c_i}), which yields the Watanabe–Yoshida conjecture for complete intersections for all these invariants, Corollary \ref{cor:wy_complete_intersections}.
    \item Adjacencies of the ADE singularities—see Remark \ref{rmk:ADE_adjacencies}—which yield the (expected) inequalities of the $F$-invariants across these singularities,
    \item Essential deformation of Gorenstein codimension 3 and Cohen–Macaulay codimension 2 ideals (more generally, licci ideals), Theorem \ref{thm:licci_ideals_wy}, which is a slight improvement over the known cases of the Watanabe–Yoshida conjecture,
    \item Generic determinantal ideals, Corollary \ref{cor:determinantal_ideals_wy}, which generalizes some bounds in \cite{huangFsignatureDeterminantalRings2026},
    \item Even linkage class of Kollar's minimal multiplicity singularities, Theorem \ref{thm:minimal_singularities_wy}.
\end{enumerate}

As a corollary of these observations on the Hilbert–Kunz multiplicity, we show that licci ideals and generic determinantal ideals satisfy the Watanabe–Yoshida conjecture. Using universal linkage and essential deformations, we also build on Aberbach and Enescu's Hilbert-Kunz multiplicity bound to construct an inequality-based condition that implies the conjecture for entire even linkage classes.

Another corollary is that the Watanabe–Yoshida conjecture for the $F$-signature—recently stated in \cite{jeffriesmaxFsign2023}—holds over complete intersections.

\subsection*{Acknowledgements}
The authors would like to thank their PhD supervisors, Ilya Smirnov and Bernd Ulrich, for fruitful discussions and guidance throughout the project. The first-named author is indebted to Ian Aberbach and Cătălin Ciupercă for letting him know their proof of the Watanabe–Yoshida conjecture for complete intersections, whose main idea is captured in Lemma \ref{pr:deformation_lemma}. They would also like to thank Karl Schwede for bringing example \ref{ex:minimal_multiplicity_does_not_localise} to their attention.

\subsection*{AI Disclosure}
The results in this article were developed by the authors without the use of AI. The authors only used generative AI (Claude Opus 5.5) for literature review.

\section{Preliminaries}
\textit{We assume all local rings to be Noetherian.}
\subsection{Some \texorpdfstring{$F$}{F}-invariants an basic properties.}
We now set up the definitions of some $F$-invariants. For an introduction to the theory of the Hilbert--Kunz multiplicity, the $F$-signature, and the $h$-function, we refer the reader to \cite{hunekesurvey2013,mengHfunction2025}. 
\begin{definition}[The Hilbert–Kunz multiplicity]
    Let $(R,\m,k)$ be a $d$-dimensional local ring of prime characteristic $p>0$. Let $\m^{[p^e]} :=(a^{p^e}:a\in \m)$. The \textit{Hilbert–Kunz function of $R$} is $e\mapsto \HK_e(R,I) := \ell_R(R/I^{[p^e]})$, and the Hilbert–Kunz multiplicity is the limit
    \begin{equation*}
        \eHK(R) = \lim_{e\rightarrow \infty} \dfrac{\HK_e(R)}{p^{de}},
    \end{equation*}
    which exists by \cite{monskyHilbertKunzFunction1983}.
\end{definition}
\begin{definition}[The $F$-signature]
    Assume further that $R$ is $F$-finite. The free rank of an $R$-module $M$ is the largest $k$ such that $R^k\rightarrow M$ has a section. The $e$-th Frobenius pushforward of $R$, denoted by $F_*^eR$, is the ring $R$ with the $R$-algebra structure induced by the $e$-th iteration of the Frobenius homomorphism, $F^e: R\rightarrow R$. Finally, set $\gamma := \log_p[k:k^p]$. The \textit{$F$-signature function of $R$} is the function $\FS_e(R) = \operatorname{frk}(F_*^eR)$, and the $F$-signature is the limit
    \begin{equation*}
        s(R) = \lim_{e\rightarrow \infty} \dfrac{\FS_e(R)}{p^{d(e+\gamma)}},
    \end{equation*}
    which exists by \cite{tuckerFsignatureExists2012}.
\end{definition}
\begin{definition}[$h$-function, \cite{mengHfunction2025,taylor2018interpolating}]
	\label{def:h_function}
Let $(R,\m,k)$ be a $d$-dimensional local ring of characteristic $p>0$. Let $I,J$ be ideals such that $I+J$ is $\m$-primary. Set
\begin{gather*}
    h_{R,I,J,e}(x) := \frac{1}{p^{ed}}\ell(R/(I^{\lceil xp^e\rceil}+J^{[p^e]})),
\end{gather*}
where, by convention, a non-positive power of an ideal is taken to be the unit ideal. The $h$-function of the triple $(R,I,J)$ is the limit of these functions:
\begin{gather*}
h_{R,I,J}(x) := \lim_{e\rightarrow\infty} h_{R,I,J,e}(x).
\end{gather*}
which exists by \cite[Theorem 3.29]{mengHfunction2025}. Also, when $R$ is clear by context, we write $h_{I,J} = h_{R,I,J}$. If $R = k[[x_1,...,x_n]]$, $I = (f)$ and $J = \m$, we will often write $h_f := h_{R,f,\m}$, and call it the $h$-function of the hypersurface $f$.
\end{definition}
We now review some properties of these invariants.
\begin{proposition}[Hilbert–Kunz function and multiplicity under some transformations]
    \label{pr: hilbert_kunz_deformations}
    Let $(R,\m,k)$ and $(S,\n,\ell)$ be local rings of characteristic $p>0$. Define $\lambda_e(R) := \frac{1}{p^{e\dim R}}\HK_e(R).$ Then, for all $e\geq 0$,
    \begin{enumerate}
    \item If $x\in \m$ is a parameter element, then $\lambda_e(R) \geq \lambda_e(R/xR)$ and $\eHK(R)\leq \eHK(R/xR)$ \cite[Proposition 3.2]{kunz1976} (or \cite[Proposition 2.13]{WY00} assuming that $x$ is $R$-regular). 
    \item If $\p\in\operatorname{Spec}R$ such that $\dim R/\p + \height \p = \dim R$, then $\lambda_e(R_\p)\leq \lambda_e(R)$ and $\eHK(R_\p)\leq \eHK(R)$ \cite[Corollary 3.8]{kunz1976}.
    \item Let $(R,\m)\rightarrow (S,\n)$ be a flat homomorphism of local rings with $\m S = \n$. Then, $\lambda_e(R) = \lambda_e(S)$ and $\eHK(R) = \eHK(S)$ \cite[Proposition 3.9]{kunz1976}.
    \end{enumerate}
\end{proposition}
\begin{proposition}[F-signature under some transformations]
    \label{pr: f_signature_deformations}
    Let $(R,\m,k)$ and $(S,\n,\ell)$ be $F$-finite local rings of characteristic $p>0$. Then,
    \begin{enumerate}
    \item (Inversion of adjunction for $F$-signature) If $x\in \m$ is an $R$-regular element, $R$ is $\mathbb{Q}$-Gorenstein and normal, then
    \begin{gather}
    \label{fm:inequality_regular_section}
    s(R)\geq s(R/xR).
    \end{gather} 
    (see discussion after \cite[Corollary 6.1]{taylorFsignature2020}, or the remark below when $R$ is Gorenstein).
    \item Let $\mathfrak{p}\in \text{Spec } R$, then $s(R_\p)\geq s(R)$ \cite[Section 9]{maFsingularities2021}.
    \item Let $(R,\m)\rightarrow (S,\n)$ be a flat homomorphism of local rings. Then $s(R)\geq s(S)$ and if $S/\m S$ is Gorenstein, then $s(S)\geq s(S/\m S)s(R)$ with equality when $S/\m S$ is regular \cite[Theorem 5.6(2)]{yaoObservationsFsignatureLocal2006}.
    \end{enumerate}
\end{proposition}
\begin{remark}[Observation from {\cite[Section 7]{maFsingularities2021}}]
    In the Gorenstein case, further assuming the ring to be complete, the inequality (\ref{fm:inequality_regular_section}) can be recovered from part (3) of the proposition above: let $(R,\m,k)$ be a Gorenstein complete local ring. For every $R$-regular element $x\in \m$, we have the containment $\Lambda[[x]]\subset R$ for any coefficient field $\Lambda\subset R$, and the inclusion is a flat homomorphism whose fiber is $R/xR$, which is also Gorenstein. Since $k[[x]]$ is regular, we obtain that $s(R) \geq s(R/xR).$
\end{remark}
\begin{theorem}
    \label{pr:h_function_deformations}
    Let $(R,\m,k)$ be an equidimensional catenary local ring of characteristic $p>0$, and $I\subset R$ an ideal such that $R/I$ is also equidimensional and catenary. Then,
    \begin{enumerate}
        \item Let $x$ be a parameter element of $R$ and $R/I$. Then, $h_{R,I,\m}(s)\leq h_{R/xR,(I+xR)/xR,\m R/xR}(s).$
        \item Let $\p\in \Spec R/I$, then $h_{R_\p,IR_\p,\p R_\p}(s) \leq h_{R,I,\m}(s).$
        \item Let $(R,\m)\rightarrow (S,\n)$ a flat homomorphism of local rings with $\m S= \n$. Then, $h_{R,I,\m}(s) = h_{S,IS,\n}(s)$.
    \end{enumerate}
\end{theorem}
\begin{proof}
      Note that the inequalities follow from the corresponding inequalities for $h_{e,R,I,\m}$, for all $e\gg 0$. Therefore, let $d = \dim R$. Therefore, fix $e\geq 1$, $q:=p^e$, $s\in \mathbb{R}$, and set $J := I^{\lceil qs\rceil}$. We will deduce the result from \ref{pr: hilbert_kunz_deformations} using the following identity:
    \begin{equation*}
    \label{eq:h_function_HK_lambda}
        h_{e,R,I,\m}(s) := \dfrac{1}{q^{d}}\HK_e(R/J) = q^{\dim R/J-d}\lambda_e(R/J).
    \end{equation*}
    \begin{enumerate}
        \item Note that $x$ is also a parameter in $R/J$, since all powers of $I$ have the same minimal primes. Hence,
        \begin{align*}
            h_{e,R,I,\m}(s) &= \frac{1}{q^{d-\dim R/J}}\lambda_e(R/J) \leq \frac{1}{q^{d-\dim R/J}}\lambda_e(R/(J+xR))\\
            &= \frac{1}{q^{d-\dim R/J}}\frac{1}{q^{\dim R/(J+xR)}}\HK_e(R/(J+xR)) \\
            &= \frac{1}{q^{d-1}}\HK_e(R/(J+xR)) = h_{e,R/xR,(I+xR)/xR,\m R/xR}(s).
        \end{align*}
        where the second-to-last identity holds because $\dim R/(J+xR) = \dim R/J-1$.
        \item Let $\p\in \Spec R/I$. Then,
        \begin{align*}
            h_{e,R,I,\m}(s) &= \frac{1}{q^{d-\dim R/J}}\lambda_e(R/J) \geq \frac{1}{q^{d-\dim R/J}}\lambda_e((R/J)_\p) \\
            &= \frac{1}{q^{d-\dim R/J}}\lambda_e(R_\p/(IR_\p)^{\lceil qs\rceil})\\
            &:= \frac{1}{q^{d-\dim R/J+\dim R_p/(IR_p)^{\lceil qs\rceil}}}\HK_e(R_\p/(IR_\p)^{\lceil qs\rceil})\\
            &= \frac{1}{q^{\dim R_\p}}\HK_e(R_\p/(IR_\p)^{\lceil qs\rceil}) =: h_{e,R_\p,IR_\p,\p R_\p}(s)
        \end{align*}
        where the third identity uses the fact that $I^kR_\p = (IR_\p)^k$, and the second-to-last holds because $R$ is equidimensional and catenary.
        \item Let $(R,\m)\rightarrow (S,\n)$ be a flat homomorphism of local rings such that $\m S = \n$. Note that, then, also $(R/J,\m/J)\rightarrow (S/JS,\n/JS)$ is a flat homomorphism of local rings with $\m S=\n$. Thus,
        \begin{equation*}
            h_{e,R,I,\m}(s) = \frac{1}{q^{d-\dim R/J}}\ell_R\left(\dfrac{R}{\m^{[q]}+J}\right) = \frac{1}{q^{d-\dim S/JS}}\ell_S\left(\dfrac{S}{\n^{[q]}+JS}\right) = h_{e,S,IS,\n}(s).
        \end{equation*}
    \end{enumerate}
\end{proof}

\subsection{Essential deformations}
In this paper, we work with pairs $(R,I)$ of local rings and ideals. Note that, in general, $I\subset R$ will not be assumed to be $\m$-primary; there should be no misunderstanding when we denote a local ring as $(R,\m)$, where $\m$ is the maximal ideal of $R$.
\begin{definition}
Let $(R,I)$ and $(S,J)$ be pairs of local ring and ideal.
    \begin{enumerate}
        \item We say $(R,I)$ and $(S,J)$ are \emph{isomorphic}, written
    $(R,I) \cong (S,J)$, if there exists a ring isomorphism
    $\phi \colon R \to S$ with $\phi(I) = J$.
    \item We say that $(S,J)$ is a localization of $(R,I)$ if $S = R_\p$ and $J = IR_\p$ for some $\p\in \Spec{R/I}$.
    \item We say $(S,J)$ is a \emph{deformation} of $(R,I)$ if there exists a sequence $\mathbf{a} = a_1, \ldots, a_n \subset S$ that is regular on $S$ and on $S/J$, such that
    \begin{equation*}
        (S/(\mathbf a),(J+(\mathbf a))/(\mathbf a))\cong (R,I).
    \end{equation*}
    \end{enumerate} 
    Finally, if $f,g\in k[[\mathbf{x}]]$, we say that $f$ is \textit{contact equivalent} to $g$, written $f\sim_c g$, if there is a $k$-algebra automorphism $\phi$ of $k[[\mathbf{x}]]$ such that $g\cdot k[[\mathbf{x}]] = \phi(f)\cdot k[[\mathbf{x}]]$.
\end{definition}
\begin{remark}[On contact equivalence]
\label{ex:contact_equivalence}
    Indeed, when $f\sim_c g$, then $(k[[\mathbf{x}]],f)\cong(k[[\mathbf{x}]],g)$. The above notion of isomorphism of pairs thus generalizes the notion of contact equivalence between two hypersurface germs.  However, over $k = \mathbb{C}$ or $k/\mathbb{F}_p$ not perfect, a ring automorphism of $k[[\mathbf x]]$ may not preserve the base field, and therefore, contact equivalence is stronger than isomorphism of the pairs.
\end{remark}
All the results in this work apply to any \textit{numerical invariant} of pairs $(R,I)$ which is \textit{compatible} under deformations, localization, and flat extension with regular closed fibers. We consider the following setup simply with the aim of comfortably working with several numerical invariants simultaneously:
\begin{definition}
\label{def:numerical_invariant}
    Let $\mathscr{C}$ be a class of isomorphism classes of pairs $(R,I)$ where $R$ is a local ring and $I\subset R$. We will write $R\in \mathscr{C}$ when $(R,0)\in \mathscr{C}$. Then, we say that $\mathscr{C}$ is
    \begin{enumerate}
        \item \textbf{Closed under localization} if $(R,I)\in \mathscr{C}\Rightarrow (R_\p,IR_\p)$ for every $\p\in \Spec{R}$.
        \item \textbf{Closed under deformation} if $ (R/xR,(I+xR)/xR) \in \mathscr{C} \Rightarrow (R,I)\in \mathscr{C}$ for any $x\in R$ that is $R$- and $R/I$-regular.
        \item \textbf{Closed under geometric equivalence} if $(R,\m)\rightarrow (S,\n)$ is a (faithfully) flat extension such that $\m S=\n$, and $(R,I),S/\m S\in \mathscr{C} \Leftrightarrow (S,IS),R/\m \in \mathscr{C}.$
    \end{enumerate}
    We will say that $\mathscr{C}$ is \textbf{closed under essential deformation} if it satisfies the three above properties.
\end{definition}
\begin{example}
    The class of pairs of $F$-finite Cohen–Macaulay local rings and Cohen–Macaulay ideals is closed under essential deformation. It is clear that it is closed under localization and deformation, so we just need to check that it is closed under extension of the residue field. Recall that a ring is $F$-finite if and only if it is excellent and the residue field is $F$-finite, by \cite[Theorem 1.7]{maFsingularities2021}. Since the closed fibers of such extensions are regular, and CM local rings are excellent, $S$ is CM if and only if $R$ is CM, and the condition holds.
\end{example}
We use the following generalization of the concept of \say{essentially a deformation}—see Definition \ref{def:essentially_a_deformation}—introduced by Huneke and Ulrich. The modification simply consists of allowing equivalence after a flat extension of the residue field, rather than only generic equivalence.
\begin{definition}
    We will write $(R,I)\rightsquigarrow (S,J)$ if there is a finite sequence of pairs $(S_i,J_i)$ such that $(S_0,J_0) = (R,I)$ and $(S_n,J_n) = (S,J)$ and
\begin{enumerate}
    \item $(S_{i+1},J_{i+1}) \cong (S_{i,\p},J_iS_{i,\p})$ for $\p\in \Spec{S_i}$.
    \item $(S_{i+1},J_{i+1})$ is a deformation of $(R,I)$.
    \item $(S_i,\m_i)\rightarrow (S_{i+1},\m_{i+1})$ is a flat extension such that $\m_i S_{i+1} = \m_{i+1}$, and $I_{i+1} = I_i S_{i+1}$, or $(S_{i+1},\m_{i+1})\rightarrow (S_{i},\m_{i})$ is a flat extension such that $\m_{i+1} S_{i} = \m_{i}$, and $I_{i} = I_{i+1} S_{i}$.
\end{enumerate}
If $\mathscr{C}$ is closed under essential deformation, and the closed fibers of the flat extensions in the sequence are contained in $\mathscr{C}$, then $(S_i,J_i)\in \mathscr{C}$ for all $i$, and then we write $(R,I)\rightsquigarrow_\mathscr{C}(S,J)$.
\end{definition}
\begin{example}
    Let $\textbf{Gor},\textbf{CI}, \textbf{CM}$ be the classes of pairs $(R,I)$ such that $R$ is a regular local ring and $I$ is, respectively, a Gorenstein, complete intersection, or Cohen–Macaulay ideal. Then, these three classes are closed under essential deformation.
\end{example}
\subsection{Numerical invariants and essential deformations.} Let $\mathscr{C}$ be a class of pairs closed under essential deformation, and $\epsilon$ a numerical invariant on $\mathscr{C}$, like the Hilbert–Kunz multiplicity, or the $h$-function. Say that $\epsilon$ cannot increase under localization, cannot decrease under deformation, and is preserved under faithfully flat extensions of the residue field. Then, we may say that $\epsilon$ has a \textit{good behavior} under the movements involved in an essential deformation, and $(R,I)\rightsquigarrow (S,J)$ implies that $\epsilon(S,J)\leq \epsilon(R,I)$. In the next lemma, we formalize this in the case of the Hilbert–Kunz multiplicity, the (negative) $F$-signature\footnote{Note that, for instance, if $R$ is an $F$-finite ring, then $s(R)\leq s(R_\p)$, so $-s(R)\geq -s(R_\p)$, so we consider the negative $F$-signature so that the inequalities agree.} and the $h$-function. In the next sections, we prove that certain deformation theory arguments are essential deformations, and the corresponding inequalities follow from this lemma, but this can be used for any numerical invariant fitting in this setup (the $F$-pure threshold? the $F$-pure defect?).

\begin{corollary}
\label{cor:ess_def_to_ineq}
Let $\mathscr{C}$ be the class of pairs such that
\begin{enumerate}
    \item $R$ and $R/I$ are Cohen–Macaulay of prime characteristic $p>0$, and $\epsilon(R,I) = \eHK(R/I),\lambda_e(R/I)$ or $h_{R,I,\m}(s)$, or
    \item the class of pairs $(R,I)$ where $R/I$ is a Gorenstein strongly $F$-regular ring, and $\epsilon(R,I) = -s(R/I)$.
\end{enumerate}
Let $(R,I)\in \mathscr{C}$, and $(R,I)\rightsquigarrow_\mathscr{C}(S,J)$. Then, $(S,J)\in \mathscr{C}$ and $\epsilon(S,J)\leq \epsilon(R,I).$
\end{corollary}

\section{Adjacency of complete intersections}
\label{sec:ci}
In this section, we model adjacencies of complete intersections using essential deformations, which allows us to translate three classical deformation theory statements in this language: adjacencies of the ADE singularities \cite{arnoldNormalFormsFunctions1972,greuelSimpleSingularitiesPositive1990}, adjacencies of hypersurfaces to the $A_2$ and $A_1$ singularities, and adjacencies of complete intersections to $A_2$ singularities and the complete intersection of two quadrics \cite{looijengaIsolatedSingularPoints1984}. At the end of the section, we go through the consequences for $F$-invariants.

\subsection{Preliminaries: Splitting Lemma, \texorpdfstring{$A_n$}{An} singularities and IFT}
Quadratic forms in arbitrary characteristic will be a common topic throughout this section, so we introduce now the basic definitions and properties we will use. Given a commutative ring $L$, for any $f \in L[x_1,\dots,x_n]$ we define \textbf{the Hessian of $f$ at $0$} as
\begin{gather*}
    H(f) := \left(\dfrac{\partial^2f}{\partial x_ix_j}(0)\right)_{1\leq i,j\leq n}.
\end{gather*}
\begin{definition}[{\cite[Lemma 7.16]{elmanQuadraticforms2008}}]
Let $k$ be an algebraically closed field and $Q\in k[\mathbf x] = k[x_1,\dots,x_n]$ be a quadratic form. We say that $Q$ is nondegenerate if its \textit{quadratic radical} is zero, i.e., if 
\begin{equation*}
    \operatorname{rad} Q := \lbrace u\in k^n: u^tH(Q)v= 0\ \forall v\in k^n \text{ and } Q(u)=0\rbrace = 0.
\end{equation*}
\end{definition}
\begin{remark}
The Hessian of the quadratic form is exactly its associated polar form in the sense of \cite{elmanQuadraticforms2008}: write $Q = \sum_{i\geq j} a_{ij}x_ix_j$, and $e_i$ are the vectors of the canonical basis of $k^n$, then, if $i\neq j$, then $\mathfrak{b}_Q(e_i,e_j) = a_{ij}$, and $\partial_{x_i}\partial_{x_j}Q =a_{ij}$, and if $i=j$, then $\mathfrak{b}_Q(e_i,e_i) := Q(2e_i)-2Q(e_i) = 2a_{ii}$ and $\partial_{x_i}^2 Q = 2a_{ii}$. Hence, over an algebraically closed field of characteristic $p\neq 2$, the quadratic form is nondegenerate if and only if it is regular, which is equivalent to the Hessian having maximal rank. However, in characteristic $2$, these two may disagree: the quadratic form $xy+z^2$ is nondegenerate in $k^3$, but its Hessian is $((1,0,0),(0,1,0),(0,0,0))$.
\end{remark}
\begin{lemma}[{\cite[Corollaries 7.30 and 7.32]{elmanQuadraticforms2008}}]
\label{lm:quadratics_standard_form}
    Let $k$ be an algebraically closed field, and $Q\in k[[\mathbf{x}]] = k[[x_1,\dots,x_n]]$ be a nondegenerate quadratic form. Then,
\begin{equation*}
    Q\sim Q_{n} := \begin{cases}
        x_1x_2+\dots+x_{n-3}x_{n-2}+x_{n-1}x_n & \text{if } n \text{ is even},\\
        x_1x_2+\dots+x_{n-2}x_{n-1}+x_n^2 & \text{if } n \text{ is odd}
    \end{cases}
\end{equation*}
Note that, if $\operatorname{char}{k}\neq 2$, there is a linear $k$-algebra automorphisms that yields $Q_n \sim x_1^2+\dots+x_n^2$.
\end{lemma}
\begin{remark}
Note that if $Q\sim Q'$ are two contact equivalent quadrics, then also $H(Q)$ and $H(Q')$ are equivalent matrices, i.e., there is some $P,Q\in GL_n(k)$ such that $H(Q') = QH(Q)P$. Hence, if the characteristic $p\neq 2$ or if $n = 2m$, then $Q\in k[[x_1,\dots,x_n]]$ is nondegenerate if and only if $\rank H(Q) = n$, and if $p=2$ and $n=2m+1$, the vector $u := (0,\dots,0,1)$ verifies that $Q_{2m+1}(u)\neq 0$ but $H(Q_{2m+1})u = 0$, so $H(Q)$ cannot have rank $2m+1$, so no quadratic form of $k^{2m+1}$ can have nondegenerate Hessian.
\end{remark}

We now introduce the ADE singularities.
\begin{definition}[ADE singularities, {\cite[Definition 1.2]{greuelSimpleSingularitiesPositive1990}}]
\label{def:ADE_singularities}
Let $(R,\m,k)$ be a $d$-dimensional Noetherian local ring, and $k[[\mathbf x]] = k[[x_1,\dots,x_{d+1}]]$. If $k$ is algebraically closed, we say that $R$ is a ($d$-dimensional) ADE singularity if $\widehat{R}\cong k[[\mathbf{x}]]/(f)$ where $f$ is contact equivalent to one of the normal forms in {\cite[Definition 1.2]{greuelSimpleSingularitiesPositive1990}}. If $k$ is not an algebraically closed field, then we say that $R$ is a $d$-dimensional ADE singularity if $R \otimes_k \overline{k}$ (equivalently, $\widehat{R}\otimes_k \overline{k}$ or $\widehat{R}\ \hat{\otimes}_k \overline{k}$) is a $d$-dimensional ADE singularity. We will use a special notation for the $A_1$ and $A_2$ singularities: 
\begin{equation*}
R_{p,d} := \mathbb{F}_p[[\mathbf x]]/(Q_{d+1}) \qandq S_{p,d} := \mathbb{F}_p[[\mathbf x]]/(Q_d + x_{d+1}^3),
\end{equation*}
for $Q_d$ as in \ref{lm:quadratics_standard_form}.
\end{definition}
\begin{remark}
In low characteristic, several normal forms for the $A_n$, $D_n$ and $E_n$ singularities may exist, different to the classical forms, usually denoted by $A_n^{r}$, $D_n^r$ and $E_n^r$. We refer to these as the $A_n$, $D_n$ or $E_n$ type singularities. However, is only one type of $A_1$ and $A_2$ singularity in every characteristic and dimension. Also, note that in characteristic 2 the $A_{2m-1}$ singularities for $m\geq 2$ are no longer of the form $Q_d+x_{d+1}^{2m}$.
\end{remark}
Given a power series $f\in k[[x_1,\dots,x_n]]$, we say that $x^2+f\in k[[x,x_1,\dots,x_n]]$ is a \textit{suspension} of $f$, and $uv+f \in k[[u,v,x_1,\dots,x_n]]$ is a \textit{double suspension}. The Splitting Lemma says that every double point is a (sequence of) suspensions or double suspensions of lower-dimensional hypersurfaces:
\begin{theorem}[Splitting Lemma, {\cite[Theorem 2.1]{greuelSplittingLemmaAny2026}}]
\label{th:splitting_lemma}
    Let $k$ be an algebraically closed field, $k[[\mathbf x]] = k[[x_1,\dots,x_n]]$, and $f\in \mathfrak{m}^2$.
    \begin{enumerate}
        \item If $\operatorname{char}{k}\neq 2$ and $r = \rank H(f)$, there is a $g\in \mathfrak{m}^3\cap k[[x_{r+1},\dots,x_{n}]]$ such that $f \sim x_1^2+\dots+x_r^2+g.$
        \item If $\operatorname{char}{k}= 2$ and $2l = \rank H(f)$, there is a $g\in \mathfrak{m}^3\cap k[[x_{2l+1},\dots,x_{n}]]$ and $\epsilon \in \lbrace 0,1\rbrace$ such that $f \sim Q_{2l}+\epsilon x_{2l+1}^2+g$.
    \end{enumerate}
\end{theorem}
For the next lemma, we will use the fact that $A_n$ singularities are $(n+1)$-determined in every characteristic—see \cite{greuelSimpleSingularitiesPositive1990}—which means that a power series $f\in k[[x_1,\dots,x_{d+1}]]$ which coincides with the normal form of a $d$-dimensional $A_n$ singularity \textit{up to degree $n+1$} is contact equivalent to that $A_n$ singularity. In particular, $f$ is an $A_1$ singularity if and only if its quadratic part $f^{(2)}$ is a nondegenerate quadratic form, by Lemma \ref{lm:quadratics_standard_form}. More generally:
\begin{theorem}[Characterization of $A_n$ singularities, \cite{greuelSimpleSingularitiesPositive1990}]
\label{th:A_n_splitting}
    Let $k$ be an algebraically closed field and set $f \in k[[\mathbf x]] = k[[x_1,\dots,x_{d+1}]]$. Denote by $f^{(2)}$ the homogeneous part of degree 2 of $f$.
    \begin{enumerate}
        \item $f$ is a $d$-dimensional $A_1$ type singularity if and only if $f^{(2)} \sim Q_{d+1}$.
        \item $f$ is either a $d$-dimensional $A_n$ type singularity for $n\geq 2$, or a $d$-dimensional $A_\infty$ singularity, if and only if $f^{(2)}\sim Q_d$.
    \end{enumerate}
\end{theorem}
\begin{proof}
    The first part follows from the fact that the $A_1$ singularity is $2$-determined. Hence, if $f^{(2)}\sim Q_{d+1}$, then $f^{(2)}$ is already an $A_1$ singularity and therefore $f$ also is. 
    
    For the second part, map $f$ through the $k$-automorphism that sends $f^{(2)}$ to $Q_d$, so we may assume that $f^{(2)} = Q_d$. First, note that, clearly, if two power series are contact equivalent, then their quadratic parts are also contact equivalent, via the same $k$-automorphism.
    \begin{enumerate}
    \item \textit{Let $\operatorname{char}k\neq 2$.} The Splitting Lemma \ref{th:splitting_lemma} yields that there is some unit $u\in k[[x_{d+1}]]$ such that $f \sim x_1^2+\dots+x_d^2+ux_{d+1}^{n+1}$ for $n\geq 2$, where we may assume that $u(0,\dots,0) = 1$. Since $p\neq 2$, Hensel's Lemma \cite[Theorem 8.3]{matsumura1989commutative} implies that there is some unit $v\in k[[x_{d+1}]]$ such that $v^2 = u^{-1}$, and therefore the $k$-automorphism $x_i\mapsto vx_i$ for $0\leq i\leq d$, and $x_{d+1}\mapsto x_{d+1}$ sends $x_1^2+\dots+x_d^2+x_{d+1}^{n+1}$ to $u^{-1}x_1^2+\dots+u^{-1}x_d^2+ux_{d+1}^{n+1}\sim f$.
    \item \textit{Let now $\operatorname{char}k = 2$ and $d = 2l$.} By the Splitting Lemma, there is some unit $u\in k[[x_{2l+1}]]$ and $\epsilon \in \lbrace 0,1\rbrace$ such that $f\sim x_1x_2+\dots+x_{2l-1}x_{2l}+\epsilon x_{2l+1}^2+ux^{n+1}_{2l+1}$ for $n\geq 2$, and the first part of this proof implies that $\epsilon = 0$. The $k$-automorphism sending $x_{2m}\mapsto u^{-1}x_{2m}$ and $x_{2m+1}\mapsto x_{2m+1}$ maps $x_1x_2+\dots+x_{2l-1}x_{2l}+x^{n+1}_{2l+1}$ to $u^{-1}x_1x_2+\dots+u^{-1}x_{2l-1}x_{2l}+x^{n+1}_{2l+1} \sim f$.
    \item \textit{Finally, let $\operatorname{char}k = 2$ and $d = 2l+1$.} Then, there is some $g\in \m^3\cap k[[x_d,x_{d+1}]]$ such that $f \sim x_1x_2+\dots+x_{d-2}x_{d-1}+x_{d}^2+g(x_{d},x_{d+1})$. Now, $x^2+g(x,y)\in k[[x,y]]$ factorizes uniquely as $uf_1f_2$ for $f_i\in \m\setminus \m^2$. If $f_1=f_2$, then $x^2+g(x,y)=uf_1^2 \sim x^2$, and therefore $f$ is contact equivalent to an $A_\infty$ singularity. If $f_1\neq f_2$, i.e., if it is reduced, it is shown in \cite[(1.1)]{kiyekEinfacheKurvensingularitatenBeliebiger1985} that either $x^2+g\sim x^2 + xy^{m}$ for some $m \geq 2$, or $\sim x^2 + xy^{m+r} + y^{2m+1}$ for some $m \geq 1$ and $1 \leq r \leq m$; i.e., $f$ is a $d$-dimensional $A_n$ type singularity for $n\geq 2$.
    \end{enumerate}
\end{proof}

Finally, we recall the Implicit Function Theorem for power series in the following form:
\begin{theorem}[Implicit Function Theorem for Power Series, {\cite[Theorem 1.1]{greuelSplittingLemmaAny2026}}]
\label{thm:implicit_function}
    Let $k$ be a field. Let $\mathbf{x} = x_1,\dots,x_n$ and $\mathbf{y} = y_1,\dots,y_m$ be indeterminates. Let $f_1,\dots,f_m\in k[[\mathbf{x},\mathbf{y}]]$ be non-units such that 
    \begin{equation*}
    \det \left(\frac{\partial f_i}{\partial y_j}(0,0)\right)_{1\leq i,j\leq m} \neq 0.
    \end{equation*}
    Then, there are power series $y_1(\mathbf{x}),\dots,y_m(\mathbf{x})\in (\mathbf x)k[[\mathbf{x}]]$ such that $f_i(\mathbf{x},y_1(\mathbf{x}),\dots,y_m(\mathbf{x})) = 0, i=1,\dots,r$. In particular, $(f_1,\dots,f_m) = (y_1-y_1(\mathbf x),\dots,y_m-y_m(\mathbf x))$.
\end{theorem}
\begin{proof}
    We only need to show the second statement. Note that the first part of the theorem implies that $f_i\in (y_1-y_1(\mathbf x),\dots,y_m-y_m(\mathbf x))$, so $f_i = \sum a_{ij}(y_j(\mathbf x)-y_j)$ for some power series $a_{ij}\in k[[\mathbf x,\mathbf y]].$ Let $A = (a_{ij})\in \mathcal{M}_{m\times m}(k[[\mathbf x,\mathbf y]])$. One sees from the identity above that
    \begin{equation*}
        A(0,0) = \left(\frac{\partial f_i}{\partial y_j}(0,0)\right)_{1\leq i,j\leq m},
    \end{equation*}
    so $A(0,0)$ is an invertible matrix. Since $(\det A)(0,0) = \det A(0,0),$ $A$ is also an invertible matrix, and therefore $(f_1,\dots,f_m) = (y_1-y_1(\mathbf x),\dots,y_m-y_m(\mathbf x))$.
\end{proof}

\subsection{Unfoldings and dense semicontinuity} The goal of this section is to show that any $d$-dimensional hypersurface that is not isomorphic to a $d$-dimensional $A_1$ singularity essentially deforms to an $A_2$ singularity. We do this using classical deformation-theory arguments, which work by performing a series of \say{unfoldings}, so the following easy lemma models unfoldings in terms of essential deformations.
\begin{definition}[Nagata extension of a local ring, \cite{jarrarPruferConditionsNagata2018}]
\label{def:nagata_extension}
    Let $(R,\m)$ be a Noetherian local ring and $X = X_1,...,X_n$ a finite collection of indeterminates. Then $R(X) = R[X]_{\m R[X]}$ is a local ring with maximal ideal $\m R[X]$ called a Nagata extension of $R$. The extension $(R,\m)\rightarrow (R(X),\m R(X))$ is faithfully flat with closed fiber $k(X)$.
\end{definition}
\begin{remark}
    \label{rmk:completion_nagata_extension}
    Note that if $R = k[[x_1,\dots,x_n]]$, then $R(t) \subsetneq k(t)[[x_1,\dots,x_n]]$ (let $g_i(X)\in k[X]$ be an infinite sequence of pairwise distinct monic irreducible polynomials, then $P := \sum \frac{t^i}{g_i(X)}\in k(X)[[t]]$, but there is clearly no $Q\in R[X]\setminus tR[X]$ such that $QP \in R[X]$.) However, $k(t)[[x_1,\dots,x_n]] = \widehat{R(t)}$. We will use this fact throughout without further mention.
\end{remark}
\begin{setting}
\label{setting}
    Throughout the section, let $\mathscr{C}$ be a class of pairs closed under essential deformation such that it contains all algebraically closed fields, and $k\in \mathscr{C}$ if and only if $k(\mathbf t)\in \mathscr{C},$ where $\mathbf t = t_1,\dots,t_m$ are indeterminates, so the class is invariant under Nagata extensions, completions and passing to algebraic closure.
\end{setting}
For instance, $\mathscr{C}$ may be $\mathbf{CM}$ or the pairs $(R,I)$ such that $R/I$ is an $F$-finite Gorenstein strongly $F$-regular ring.

\begin{definition}[Unfolding, {\cite[Definition 2.5]{greuelIntroductionSingularities2007}}]
    A power series $F\in k[[\mathbf x]][\mathbf t]$ is called an unfolding of $f\in k[[\mathbf{x}]] = k[[x_1,\dots,x_n]]$ if $F(\mathbf x,\mathbf 0) = f$.
\end{definition}
\begin{lemma}
    \label{pr:deformation_lemma}
Let $(R,\m,k)$ be a local ring, let $\mathbf t = t_1,\dots,t_m$ be indeterminates, $\underline f = f_1,...,f_n\in \m$ an $R$-regular sequence, and $\underline{F}=F_1,\dots,F_n\in k[[\mathbf x]][\mathbf t]$ such that $F_i$ is unfolding of $f_i$. Then, $\underline{F}$ is an $R(\mathbf{t})$-regular sequence. Furthermore, if $(R,\underline f)\in \mathscr{C}$, then $(R,\underline{f})\rightsquigarrow_{\mathscr{C}}(R(\mathbf{t}),\underline{F})$.
\end{lemma}
\begin{proof}
    Note that $\underline{t},\underline{F}$ is an $R[\mathbf t]_{\m+(\mathbf t)}$-regular sequence, and therefore also $\underline{F},\underline{t}$ is an $R[\mathbf t]_{\m+(\mathbf t)}$-regular sequence. Since $R(\mathbf t)$ is a localization of $R[\mathbf t]_{\m+(\mathbf t)}$, both claims follow.
\end{proof}

\begin{corollary}
\label{cor:deformation_inequality}
If $\underline F \in k[[\mathbf x,\mathbf t]]$ are unfoldings of $\underline f\in k[[\mathbf x]],$ then $(k[[\mathbf x]],\underline f)\rightsquigarrow_\mathscr{C}(k[[\mathbf x]](\mathbf t),\underline F)$. In particular, let $K := \overline{k(\mathbf t)}$; if $(K[[\mathbf x]],\underline{g}) \cong (K[[\mathbf x]],\underline F)$ for some $\underline{g}=g_1,\dots,g_n\in k[[\mathbf x]]$, then $(k[[\mathbf x]],\underline f)\rightsquigarrow_\mathscr{C}(k[[\mathbf x]],\underline g)$.
\end{corollary}
\begin{proof}
    Simply note that $K\in \mathscr{C}$ by the Setting \ref{setting}, and $k[[\mathbf x]]\rightarrow K[[\mathbf x]]$ is a faithfully flat extension whose closed fiber is a field.
\end{proof}
Before we go on to the next section, where we will use the corollary above repeatedly, we show that a particular example of dense semicontinuity can be generalized using this setup. Let $k$ be a field and $f,h\in (\mathbf x)k[[\mathbf x]]$ two power series, and let $\epsilon$ be some numerical invariant, like the Hilbert–Kunz multiplicity or the (inverse of) $F$-signature. Then, we wonder what is the behavior of $\epsilon(\mathbf x)$.
\begin{corollary}
\label{cor:dense_upper_semicontinuity}
Let $K$ be an algebraically closed uncountable field, and $f,h\in (\mathbf x)K[[\mathbf x]]$ such that $(K[[\mathbf x]],f)\in \mathscr{C}$. Then there is a co-countable subset\footnote{A set whose complementary is countable} $\Lambda\subset K$ such that, for all $a\in \Lambda$, we have $(K[[\mathbf{x}]],f)\rightsquigarrow_\mathscr{C}(K[[\mathbf x]],f+ah)$.
\end{corollary}
\begin{proof}
Let $k\subset K$ be the algebraic closure of the smallest subfield containing the coefficients of $f$ and $h$. This set is countable, since $f$ and $h$ have only countably many coefficients, and the algebraic closure of a countable field is countable. Hence, $\Lambda:=K\setminus k\neq \varnothing$ and it is a co-countable subset of $K$. Let $\pi \in \Lambda$.

Note that $(k[[\mathbf x]],f)\in \mathscr{C}$ since $k$ is algebraically closed, and Lemma \ref{pr:deformation_lemma} then yields that $(k[[\mathbf x]],f)\rightsquigarrow_\mathscr{C}(k[[\mathbf x]](\pi),f+\pi h)$. Since $k[[\mathbf x]]\rightarrow K[[\mathbf x]]$ if a flat extension of the residue field to an algebraically closed field, and $k[[\mathbf x]](\pi)\rightarrow K[[\mathbf x]]$ is the composition of a completion with another flat extension of the residue field to an algebraically closed field, we conclude that $(K[[\mathbf x]],f)\rightsquigarrow_\mathscr{C}(K[[\mathbf x]],f+\pi h)$ given that
\begin{equation*}
    (k[[\mathbf x]],f) \rightsquigarrow_\mathscr{C}(K[[\mathbf x]],f)\rightsquigarrow_\mathscr{C}(k[[\mathbf x]](\pi),f+\pi h)\rightsquigarrow_\mathscr{C}(K[[\mathbf x]],f+\pi h).
\end{equation*}
\end{proof}
\begin{remark}
    In the case of Hilbert–Kunz multiplicity, Corollary \ref{cor:deformation_inequality} generalizes \cite[Proposition 4.2]{enescushimomotoDenseUpperSemicontinuity2005}. However, the semicontinuity in families of the $F$-signature or the $h$-function is not that clear, so the above lemma yields that these invariants are dense semicontinuous along the fibers of families of the form $K[t]\rightarrow K[[\mathbf x]][t]/(f+th)$, provided $K$ is uncountable and algebraically closed.
\end{remark}
\begin{corollary}[Dense upper semicontinuity, cf. {\cite[Theorem 2.6]{enescushimomotoDenseUpperSemicontinuity2005}}]
    Let $K$ be an uncountable algebraically closed field of characteristic $p>0$. Let $f,h\in K[[\mathbf x]]$. Then, there exists a co-countable set $\Lambda\in K$ such that, for all $a\in \Lambda$,
    \begin{align*}
        s(K[[\mathbf x]]/(f+ah))&\geq s(K[[\mathbf x]]/(f)),\\
        \eHK(K[[\mathbf x]]/(f+ah))&\leq s(K[[\mathbf x]]/(f)),\\
        h_{f+ah}(s)&\leq h_{f}(s), \forall s\in \mathbb{R}.
    \end{align*}
\end{corollary}
\begin{proof}
    In the case of the Hilbert–Kunz and the $F$-signature, the result follows immediately from \ref{cor:ess_def_to_ineq} and \ref{cor:dense_upper_semicontinuity}. For the $h$-function, note that Corollaries \ref{cor:ess_def_to_ineq} and \ref{cor:dense_upper_semicontinuity} imply that for each $s\in \mathbb{R}$, there is a co-countable set $\Lambda_s\subset K$ such that $h_{f+ah}(s)\leq h_f(s)$ for all $a\in \Lambda_s$. The countable intersection of a co-countable set is still co-countable, so $\Lambda := \bigcap_{s\in \mathbb{Q}}\Lambda_s\subset K$ is a co-countable such that $h_{f+ah}(s)\leq h_f(s)$ for all $s\in \mathbb{Q}$, and since the $h$-function is continuous, we conclude that $h_{f+ah}(s)\leq h_f(s)$ for all $s\in \mathbb{R}$.
\end{proof}
\begin{remark}
\label{rmk:ADE_adjacencies}
    An easy but interesting application of the lemma above is translating the well-known adjacencies of the ADE singularities to inequalities of their Hilbert–Kunz multiplicities and $F$-signature. In \cite[Corollary 8.7]{arnoldNormalFormsFunctions1972} or \cite[Section 4]{greuelSimpleSingularitiesPositive1990}, one may find adjacency diagrams of the ADE singularities in different dimensions and characteristics. In dimension $d\geq 1$ and characteristic $p\neq 2,3,5$, the following adjacencies exist:
\begin{center}
\begin{tikzpicture}[
    every node/.style={font=\small},
    arr/.style={-{Stealth[length=4pt]}, thin}
  ]
  
  \node (A1) at (0, 2)   {$A_1$};
  \node (A2) at (1.5, 2) {$A_2$};
  \node (A3) at (3, 2)   {$A_3$};
  \node (A4) at (4.5, 2) {$A_4$};
  \node (A5) at (6, 2)   {$A_5$};
  \node (A6) at (7.5, 2) {$A_6$};
  \node (A7) at (9, 2)   {$A_7$};
  \node (A8) at (10.5,2) {$A_8$};
  \node      at (11.5,2) {$\cdots$};
  
  \node (D4) at (3, 1)   {$D_4$};
  \node (D5) at (4.5, 1) {$D_5$};
  \node (D6) at (6, 1)   {$D_6$};
  \node (D7) at (7.5, 1) {$D_7$};
  \node (D8) at (9, 1)   {$D_8$};
  \node      at (10.5,1) {$\cdots$};
  
  \node (E6) at (4.5, 0) {$E_6$};
  \node (E7) at (6, 0)   {$E_7$};
  \node (E8) at (7.5, 0) {$E_8$};
  
  \draw[arr] (A2)  -- (A1);
  \draw[arr] (A3)  -- (A2);
  \draw[arr] (A4)  -- (A3);
  \draw[arr] (A5)  -- (A4);
  \draw[arr] (A6)  -- (A5);
  \draw[arr] (A7)  -- (A6);
  \draw[arr] (A8)  -- (A7);
  
  \draw[arr] (D5)  -- (D4);
  \draw[arr] (D6)  -- (D5);
  \draw[arr] (D7)  -- (D6);
  \draw[arr] (D8)  -- (D7);
  
  \draw[arr] (E7)  -- (E6);
  \draw[arr] (E8)  -- (E7);
  
  \draw[arr] (D4)  -- (A3);
  \draw[arr] (D5)  -- (A4);
  \draw[arr] (D6)  -- (A5);
  \draw[arr] (D7)  -- (A6);
  \draw[arr] (D8)  -- (A7);
  
  \draw[arr] (E6)  -- (D5);
  \draw[arr] (E7)  -- (D6);
  \draw[arr] (E8)  -- (D7);
  
  \draw[arr] (E6)  -- (A5);
  \draw[arr] (E7)  -- (A6);
  \draw[arr] (E8)  -- (A7);
  
  \end{tikzpicture}
\end{center}
i.e., for every pair $f\rightarrow g$, there exists an unfolding $F_\mathbf{t}\in k[[\mathbf x,t_1,\dots,t_m]]$ of $f$ such that, over any algebraically closed field $K/k$, $(K[[\mathbf x]],F_\mathbf{s}) \cong (K[[\mathbf x]],g)$ for every $\mathbf{s}\in K^m$ such that $s_i\neq 0$, $i=1,\dots,m$. The dense semicontinuity lemma above implies that $s(k[[\mathbf x]]/f)\leq s(k[[\mathbf x]]/g)$, $\eHK(k[[\mathbf x]]/g)\geq \eHK(k[[\mathbf x]]/f)$ and $h_{g}(s)\geq h_f(s),$ for all $s\in \mathbb{R}$. In \cite[Section 4]{greuelSimpleSingularitiesPositive1990}, the reader may find adjacencies of ADE singularities only present in characteristics $2,3,5$, although the surface case in characteristic 2 is not covered for the cases $D\rightarrow A$ and $E\rightarrow A$.
\end{remark}
Here we write the adjacency of the $A_n$ singularities since we will use it in the main argument in the next section.
\begin{lemma}[Adjacency of the $A_n$ singularities]
    \label{pr:adjacency_A_n}
Let $f\in k[[\mathbf x]] = k[[x_1,\dots,x_{d+1}]]$ be a $d$-dimensional $A_n$-type singularity, for $\infty\geq n\geq 2$, and $g$ be a $d$-dimensional $A_2$ singularity. Then,
\begin{equation*}
    (k[[\mathbf x]],g)\rightsquigarrow_\mathscr{C} (k[[\mathbf x]],f).
\end{equation*}
\end{lemma}
\begin{proof}
By \ref{cor:dense_upper_semicontinuity}, we only need to find an unfolding $F_t$ such that $F_0 = f$, and $F_t \sim g$ over $K := \overline{k(t)}$. Let $p = \operatorname{char} k$.

First, let $p\neq 2$, or $d=2l$. Then, $f = Q_{2l}+x_{d+1}^{n+1}$, and $g = Q_{2l}+x_{d+1}^3$, and the unfolding $F_t := f+tx_{d+1}^3 = Q_{2l}+ux_{d+1}^3\in k[[\mathbf x]][t]$ is contact equivalent to $g$ as a power series of $K[[\mathbf x]]$.

Let now $p=2$ and $d = 2l+1$. By doing double suspensions of the unfolding, we may assume that $d = 1$, so we work in $k[[x,y]]$. Note that $f(x,y)\sim g(x,y)$ if and only if $f(x,y)+h(\mathbf z) \sim g(x,y)+h(\mathbf z)$, so we may assume that $d = 1$. We may also assume that $n>2$. Now, we know that either 
\begin{enumerate}
    \item $f = x^2+xy^m$ (type $A_{2m-1}$), or
    \item $f = x^2+y^{2m+1}$ if $r=0$ or $f = x^2+y^{2m+1}+xy^{2m-r}$ if $1\leq r\leq m-1$ (type $A_{2m}^r$).
\end{enumerate}
Since $A_2$ singularities are $3$-determined, the unfoldings $x^2 + xy^m + ty^3$, $x^2+y^{2m+1}+ty^3$ and $x^2+y^{2m+1}+xy^{2m-r}+ty^3$ are contact equivalent to the $A_2$ singularity in $K[[\mathbf x]]$.
\end{proof}
\subsection{Adjacencies of complete intersections}
\label{subsec:adjacency_c_i}
\textit{For the rest of this section, we still work under the assumptions in Setting \ref{setting}.} Here we show that a $d$-dimensional complete intersection that is not a $d$-dimensional $A_1$ singularity essentially deforms to a $d$-dimensional $A_2$ singularity. We do this in three steps: first, showing that $A_n$ singularities with $n\geq 1$ essentially deform to an $A_2$ singularity (which we proved in \ref{pr:adjacency_A_n}), then showing that any hypersurface different from an $A_1$ singularity essentially deforms to an $A_n$ singularity with $n\neq 1$, and finally that any complete intersection essentially deforms to a hypersurface that is not an $A_1$ singularity. For that, one needs only use unfoldings. We provide them in the proofs for the reader's convenience.

\begin{proposition}[The hypersurface case]
    \label{pr: hypersurface_case}
Let $k$ be a field of characteristic $p>0$, set $R := k[[x_1,\dots,x_{d+1}]]$ with maximal ideal $\m$, and $0\neq f\in \m^2$. If $f$ is not a $d$-dimensional $A_1$ singularity, then there is some $d$-dimensional $A_n$ singularity $g$ with $2\leq n\leq \infty$ such that $(k[[\mathbf x]],f)\rightsquigarrow_\mathscr{C}(k[[\mathbf x]],g)$.
\end{proposition}
\begin{proof}
For simplicity, we may assume that $k$ is algebraically closed. Due to \ref{th:A_n_splitting} and \ref{th:splitting_lemma}, 
    \begin{enumerate}
    \item if $p\neq 2$, we may assume that $f = x_1^2+\dots+x_r^2+G$ for some $G\in \m^3\cap k[[x_{r+1},\dots,x_{d+1}]]$ and $r<d+1$, and 
    \item if $p=2$, we may assume that $f = Q_{2l}+\epsilon x_{2l+1}^2+G(x_{2l+1},\dots,x_{d+1})$ for some $\epsilon \in\lbrace 0,1\rbrace$, $G\in \m^3\cap k[[x_{2l+1},\dots,x_{d+1}]]$, and $2l+1\leq d$. 
    \end{enumerate}
    Set $K = \overline{k(t)}$, and define the unfolding $F_t := f+tQ_d \in k[[\mathbf x]](t)$. A linear $K$-automorphism of $K[[\mathbf x]]$ yields $F_t^{(2)} = Q_{2l}+\epsilon x_{2l+1}^2+tQ_d \sim Q_d$ for every $p>0$, so \ref{th:A_n_splitting} implies that $(K[[\mathbf{x}]],F_t)\cong (K[[\mathbf{x}]],g)$ where $g\in k[[\mathbf{x}]]$ is an $A_n$ singularity for $\infty\geq n\geq 2$. Corollary \ref{cor:deformation_inequality} and \ref{pr:adjacency_A_n} then yield the result.
\end{proof}

\begin{lemma}[cf. {\cite[Proposition 7.18]{looijengaIsolatedSingularPoints1984}}]
\label{lm:complete_intersections}
Let $k$ be a field of characteristic $p>0$, and $\mathbf x = x_1,\dots,x_{d+c}$, $c\geq 2$. Let $f_1,\dots,f_c$ be a regular sequence. Then, $(k[[\mathbf x]],(f_1,\dots,f_c))\in \mathscr{C}$. Assume $f_i\in \m^2$. Then, there exists $(S,J)$ such that $S$ is a regular local ring and $S/J$ is a $d$-dimensional $A_2$ singularity, and
\begin{equation*}
(k[[\mathbf x]],(f_1,\dots,f_c))\rightsquigarrow_\mathscr{C}(S,J).
\end{equation*}
\end{lemma}
\begin{proof}
    We may assume that $k$ is algebraically closed. Given two nondegenerate quadratic forms over an algebraically closed field of any characteristic, there is a linear combination that is degenerate. Therefore, we may assume after a linear $k$-automorphism that $f_1^{(2)}$ does not depend on $x_1$. Let $\mathbf t = t_2,\dots,t_c$ be indeterminates and define
    \begin{equation}
    \label{eq:deformation_down_to_A_2}
        J' := (f_1,f_2+t_2x_{d+2},\dots,f_c+t_cx_{d+c})\subset S':=k[[x_1,\dots,x_{d+c}]](\mathbf t).
    \end{equation}
    Lemma \ref{pr:deformation_lemma} yields that $(R,I)\rightsquigarrow_\mathscr{C}(S',J')$. Set $K := \overline{k(t)}$, $S := K[[\mathbf x]]$ and $J = J'S$; note that $(S,J)\in \mathscr{C}$ and $(S',J')\rightsquigarrow_\mathscr{C}(S,J)$. We now prove that $S/J \cong K[[x_1,\dots,x_{d+1}]]/g$ where $g$ is not an $A_1$ singularity.

    By the Implicit Function Theorem \ref{thm:implicit_function} in $S$, there are power series $y_i\in \m \cap K[[x_1,\dots,x_{d+1}]]$ such that, for $i=2,\dots,c$,
    \begin{equation*}
    f_i(x_1,\dots,x_{d+1},y_2,\dots,y_c)+t_iy_i = 0,
    \end{equation*}
    and $(f_2+t_ix_{d+2},\dots,f_c+t_cx_{d+c}) = (x_{d+2}-y_2,\dots,x_{d+c}-y_c).$ In particular, $J = (g,x_{d+2}-y_2,\dots,x_{d+c}-y_c),$ where $g:=f_1(x_1,\dots,x_{d+1},y_2,\dots,y_c)$, so $S/J \cong K[[x_1,\dots,x_{d+1}]]/(g)$ is a $d$-dimensional hypersurface singularity. Theorem \ref{th:A_n_splitting} implies that $g$ is a $d$-dimensional $A_1$ singularity if and only if $g^{(2)} = Q_{d+1}$, for $Q_{d+1}$ as in \ref{lm:quadratics_standard_form}, so it is enough to show that $g^{(2)}$ does not depend on $x_1$. Indeed, given that $f_i\in \m^2$ and $y_i\in \m$, we have that
    \begin{equation*}
        y_i = -\frac{1}{t_i}f_i(x_1,\dots,x_{d+1},y_2,\dots,y_c)\in \m^2\cap K[[x_1,\dots,x_{d+1}]],
    \end{equation*}
    and therefore $g^{(2)} = f_1^{(2)}$, which does not depend on $x_1$.
\end{proof}
\begin{remark}[Adjacency of c.i. to a complete intersection of two quadrics]
If, instead of \ref{eq:deformation_down_to_A_2}, we define $J := (f_1+t_1Q,f_2+t_2Q,f_3+t_3x_{d+3},\dots+f_c+t_cx_{d+c})\subset k[[\mathbf x]](t_1,\dots,t_c)$, with $t_1,\dots,t_c$ indeterminates, and $Q := Q_{d+1}$, then $S/J$ is isomorphic to the complete intersection of two quadrics. This would then recover the classical fact that complete intersections of codimension $\geq 2$ are all adjacent to the complete intersection of two quadrics \cite[Section 7.C]{looijengaIsolatedSingularPoints1984}. In particular, the Hilbert–Kunz multiplicity of every complete intersection of codimension at least 2 is bounded below by the complete intersection of two quadrics. This quantity is expected to be significantly larger than the Hilbert–Kunz multiplicity of the $A_1$ and $A_2$ singularities.
\end{remark}

\subsection{The Watanabe–Yoshida conjecture}
In 2005, Watanabe and Yoshida conjecture the following:
 \begin{conjecture}[The Watanabe-Yoshida conjecture, \cite{WY05}]
    \label{cj:WY_conj}
        Let $(R,\m,k)$ be an unmixed non-regular local ring of characteristic $p>2$ and dimension $d \geq 2$, and $R_{p,d}:=k[[x_0,\dots,x_d]]/(x_0^2+\dots+x_d^2)$. Then $\eHK(R) \geq \eHK(R_{p,d})$. Suppose that $k = \bar{k}$. Then, equality holds if and only if $R$ is a $d$-dimensional $A_1$ singularity.
    \end{conjecture}
We recall here all the known cases of the conjecture to date:
\begin{theorem}[The Watanabe–Yoshida conjecture]
\label{th:WY_settled_cases}
    Let $(R,\m,k)$ be an unmixed local ring of characteristic $p>0$ and dimension $d\geq 2$. Further assume that $R$ is either (i) a complete intersection, or (ii) $p>2$ and $2\leq d \leq 7$, or (iii) $p=2$ and $2\leq d\leq 6$. Then, $\eHK(R)\geq \eHK(R_{p,d})$, with equality if and only if $R$ is an $A_1$ singularity.
\end{theorem}
\begin{proof}
    The inequality $\eHK(R)\geq \eHK(R_{p,d})$ is due to \cite{WY01,WY05} for dimensions 2 through 4, to \cite{aberbachenescu2013,coxsteibaberbach2024} for dimensions $5$ through $7$, and \cite{enescushimomotoDenseUpperSemicontinuity2005} for complete intersections of any dimension. The equality part of the statement is due to \cite{castilloreyStrong2025}.
\end{proof}
Recently, in 2023 \cite{jeffriesmaxFsign2023}, Jeffries et al. conjectured that the Watanabe–Yoshida conjecture \ref{cj:WY_conj} also holds for the $F$-signature:
\begin{conjecture}[Conjecture 2.10, \cite{jeffriesmaxFsign2023}]
\label{cj:WY_F_signature}
Let $(R,\m,k)$ be a non-regular $F$-finite local ring of characteristic $p>0$ and dimension $d\geq 2$. Then,
\begin{gather*}
s(R)\leq 2-\eHK(R_{p,d}) = s(R_{p,d}),
\end{gather*}
for $R_{p,d}$ as in \ref{def:ADE_singularities}. Moreover, the equality holds if and only if $R$ is a $d$-dimensional $A_1$ singularity.
\end{conjecture}
We review the known cases of the conjecture:
\begin{theorem}
    Let $(R,\m,k)$ be a non-regular $F$-finite local ring of characteristic $p>0$ and dimension $d\geq 2$. Then, Conjecture \ref{cj:WY_F_signature} holds if:
    \begin{enumerate}
        \item $R$ is non-Gorenstein or non-F-rational, by \cite[Proposition 4.1]{jeffriesmaxFsign2023} and \cite{hunekeTwoTheoremsMaximal2004}.
        \item $e(R) = 2$, given that $s(R) = 2-\eHK(R)$ \cite{WY01}.
        \item $\dim R = 2$, given that a two-dimensional Gorenstein $F$-rational singularity is an $F$-rational double point \cite{WY01}.
        \item $\dim R = 3$ provided $e(R) <16$, by \cite[Theorem 4.15]{jeffriesmaxFsign2023}.
        \item $R$ has minimal multiplicity, by \cite[Corollary 4.8]{jeffriesmaxFsign2023}.
        \item $R = k[X_{n\times n}]/(\det X)$ is a determinantal hypersurfaces, by the main theorem in \cite{huangFsignatureDeterminantalRings2026}.
    \end{enumerate}
\end{theorem}

The results of the previous section allow us to answer the conjecture for complete intersections directly.
\begin{proposition}
    Let $k$ be a field of characteristic $p>0$, $\mathbf x = x_1,\dots,x_{d+c}$ indeterminates, and $f_1,\dots,f_c\in (\mathbf x)^2k[[\mathbf x]]$ a regular sequence, so that $k[[\mathbf x]]/(f_1,\dots,f_c)$ is $d$-dimensional. If $k[[\mathbf x]]/(f_1,\dots,f_c)$ is not an $A_1$ singularity, then
    \begin{enumerate}
        \item $\eHK(R) \geq \eHK(S_{p,d}),$
        \item $\lambda_e(R)\geq \lambda_e(S_{p,d}),$ for all $e\geq 1$
        \item $s(R) \leq s(S_{p,d}),$ if we further assume that $k$ is an $F$-finite field.
        \item $h_{\m,I}(t)\geq h_{\m,Q_d+x_{d+1}^3}(t)$ for all $t\in \mathbb{R}$.
    \end{enumerate}
\end{proposition}
\begin{proof}
    By \ref{cor:ess_def_to_ineq}, we only need that there is $(k[[\mathbf x]],(f_1,\dots,f_c))\rightsquigarrow(S,J)$ such that $S/J$ is an $A_2$ singularity. If $c = 1$, this is Lemma \ref{pr: hypersurface_case}, and if $c\geq 2$, then it is Lemma \ref{lm:complete_intersections}.
\end{proof}
\begin{corollary}[The WY conjecture for complete intersections]
    \label{cor:wy_complete_intersections}
Let $(R,\m,k)$ be a $d$-dimensional local ring of prime characteristic $p>0$.
\begin{enumerate}
\item If $R$ is a complete intersection, and it is not a $d$-dimensional $A_1$ singularity, then $\eHK(R)\geq \eHK(S_{p,d})$ and $\lambda_e(R)\geq \lambda_e(S_{p,d})$.
\item If $R$ is also $F$-finite and a complete intersection, then $s(R)\leq s(S_{p,d})$.
\end{enumerate}
In particular, since $\eHK(R_{p,d})<\eHK(S_{p,d})$ by \cite{castilloreyStrong2025}, Conjectures \ref{cj:WY_conj} and \ref{cj:WY_F_signature} hold if $R$ is a complete intersection.
\end{corollary}

\section{Licci Ideals}
Let $(R,\mathfrak{m})$ be a Noetherian local ring. Let $I,J \subset R$ be Cohen-Macaulay ideals of the same height. We say that $I$ and $J$ are \textit{linked} via the complete intersection ideal $C \subset R$ if $C:_RI = J$ and $C:_R J = I.$ More generally, we say that $I$ and $J$ are in the same \textit{linkage class} if $I = I_0 \sim_{C_0} I_1\sim \cdots \sim_{C_n} I_{n} = J.$ We say an ideal is \textbf{\textit{licci}} if it is in the \textbf{l}inkage \textbf{c}lass of a \textbf{c}omplete \textbf{i}ntersection.

Licci ideals generalize two important families of ideals in deformation theory: perfect ideals of codimension two and Gorenstein ideals of codimension three. Indeed, Huneke and Ulrich showed in 1987 that a licci ideal that is not a complete intersection essentially deforms into one of these two classes. More concretely, they showed that they all essentially deform into $I_2(X_{2\times 3})$, the ideal of $2\times 2$ minors of a $2\times 3$ generic matrix, which is perfect of codimension two; or $\operatorname{Pf}_4(X_{5\times 5})$, the Pfaffians of a $5\times 5$ generic antisymmetric matrix, which is Gorenstein of codimension 3.

Aberbach and Enescu \cite{aberbachenescu2013} already computed lower bounds for the Hilbert–Kunz multiplicity of these two specific ideals, and upper bounds for the $F$-signature are present in work by Singh \cite{singh2005f} and, more recently, by Lyle \cite{lyleFrobeniusMultiplicitiesFsignatures2026}. In this section we simply put together all this information to obtain the Watanabe–Yoshida conjecture for licci ideals:
\begin{theorem}
    Let $(R,\mathfrak{m})$ be a regular local ring of characteristic $p > 0$. Let $I \subset R$ be a licci ideal. Then, $R/I$ satisfies conjectures \ref{cj:WY_conj} and \ref{cj:WY_F_signature}. In particular, the conjectures hold for Cohen–Macaulay ideals of codimension 2 and Gorenstein ideals of codimension 3.
\end{theorem}

\subsection{Pairs and essential deformations} We now recall the notion of essential deformation from \cite{hunekeStructureLinkage1987}.
\begin{definition}[Definition 2.1, \cite{hunekeStructureLinkage1987}]
\label{def:equivalences_pairs}
Let $(R, I)$ and $(S, J)$ be pairs consisting of Noetherian rings
$R$, $S$ and ideals $I \subset R$, $J \subset S$.
\begin{enumerate}
    \item We say $(R,I)$ and $(S,J)$ are \emph{equivalent},
    written $(R,I) \equiv (S,J)$, if there
    exist finite sets of indeterminates $X$ over $R$ and $Z$ over $S$ such
    that $(R[X], IR[X]) \cong (S[Z], JS[Z])$.
    \item We say $(R,I)$ and $(S,J)$ are \emph{generically equivalent},
    written $(R,I) \approx (S,J)$, if there
    exist finite sets of indeterminates $X$ over $R$ and $Z$ over $S$ such
    that $(R(X), IR(X)) \cong (S(Z), JS(Z))$.
\end{enumerate}
\end{definition}
\begin{setting}
Throughout this section, we let $\mathscr{C}$ be the class of Cohen–Macaulay rings with Cohen–Macaulay ideals. Let $(R,\m,k)$ be a regular local ring and let $I\subset R$ be a licci ideal. Clearly, $(R,I)\in \mathscr{C}$.
\end{setting}
\begin{remark}
    Note that if $(R,I)\approx (S,J),$ then $(R,I)\rightsquigarrow (S,J)$ and $(S,J)\rightsquigarrow(R,I)$, because $R\rightarrow R(\mathbf t)$ are flat extensions whose closed fiber are fields.
\end{remark}
\begin{definition}[Essentially a deformation, {\cite[Definition 2.2]{hunekeStructureLinkage1987}}]
\label{def:essentially_a_deformation}
Let $(R, I)$ and $(S, J)$ be pairs consisting of Noetherian local rings
$R$, $S$ and ideals $I \subset R$, $J \subset S$. We say $(S,J)$ is essentially a deformation of $(R,I)$, if there exists a finite sequence of pairs of local rings and ideals $(S_i, J_i)$, $0 \le i \le n$, with $(S_0, J_0) = (R, I)$ and $(S_n, J_n) = (S,J)$, such that for each $0 \le i \le n-1$ one of the following holds:
    \begin{enumerate}
        \item $(S_{i+1}, J_{i+1}) = \bigl((S_i)_\mathfrak{p},\,
        (J_i)_\mathfrak{p}\bigr)$ for some
        $\mathfrak{p} \in \operatorname{Spec}(S_i)$;
        \item $(S_{i+1}, J_{i+1})$ is a deformation of $(S_i, J_i)$;
        \item $(S_{i+1}, J_{i+1}) \approx (S_i, J_i)$.
    \end{enumerate}
\end{definition}
The main use of this notion of deformation in \cite{hunekeStructureLinkage1987} is to show that the $n$-th universal linkage is essentially a deformation of any $n$-th linkage class. In this work, we use this concept for a different purpose. We introduce this notion to obtain a unified approach to the Watanabe--Yoshida conjecture for complete intersections, considering several $F$-invariants simultaneously, and to extend the result to Licci ideals.

\subsection{Some lower bounds}
We use the following monotonicity result:
\begin{theorem}[\cite{pakQuadricsEhrhart2026,mengQuadrics2026,castilloreyStrong2025}]
    \label{th:quadrics_decreasing}
    The function $(p,d)\mapsto \eHK(R_{p,d})$ is a decreasing function on both coordinates, i.e., $\eHK(R_{p_0,d_0})\geq \eHK(R_{p,d})$ for all $p\geq p_0>0$ and $d\geq d_0\geq 1$.
\end{theorem}

\begin{proposition}[Aberbach–Enescu, Section 4, \cite{aberbachenescu2013}]
\label{pr:deformation_class_gorenstein}
Let $d\geq 7$ and $(P,\m,k)$ be a $(d-7)$-dimensional local regular ring of characteristic $p>0$. Let $R = (P[X]/\operatorname{Pf}_4(X))_{\m+(X)}$ where $X$ is a generic alternating $5\times 5$ matrix, and $\operatorname{Pf}_4(X)$ the ideal generated by the maximal Pfaffians of the matrix $X$. Then $R$ is $d$-dimensional, and
\begin{gather*}
    \eHK(R)> \eHK(R_{p,d}).
\end{gather*}
\end{proposition}
\begin{proof}

Let $d-7 = \dim P$. Note that $\widehat{R} = S/J$ where
\begin{gather*}
    S = k[[x_1,\dots,x_{\dim P},X]]
\end{gather*}
and $J = \operatorname{Pf}_4(X)S$. Since the variables $x_1,\dots,x_{\dim P}$ do not appear in the generators of $J$, we have $\eHK(S/J) = \eHK(k[[X]]/\operatorname{Pf}_4(X))$.

The ideal $\operatorname{Pf}_4(X)\subset k[[X]]$ is a Gorenstein ideal of grade 3 by the Buchsbaum–Eisenbud structure theorem \cite{buchsbaumAlgebraStructuresFinite1977}, and $\m$ is minimally generated by $10$ variables, so $\dim k[[X]]/\operatorname{Pf}_4(X) = 7$. Since the matrix $X$ is of size $5\times 5$, \cite[Example in Section 5]{herzogGrobnerBasesMultiplicity1992} implies that $e(R) = \frac{2\cdot 3\cdot 5}{6} = 5$. By \cite[Theorem 3.2]{aberbachenescu2013} using $\dim k[[X]]/\operatorname{Pf}_4(X)=7$, $e(k[[X]]/\operatorname{Pf}_4(X))=5$, $r = 3$ and $s = 3.32$, which yields
\begin{gather*}
    \eHK(R) = \eHK(k[[X]]/\operatorname{Pf}_4(X)) \geq 1.112 > \eHK(R_{2,7}) = 2^{4}/(2^4-1) \approx 1.06,
\end{gather*}
where the value of $\eHK(R_{2,2m-1})$ is due to \cite[Theorem 3.10]{castilloreyStrong2025}. Due to \ref{th:quadrics_decreasing}, the function $p\mapsto \eHK(R_{p,7})$ is decreasing, and $\eHK(R_{p,d})> \eHK(R_{p,d+1})$ for all $d\geq 1$ and $p>0$. In particular, $\eHK(R)>\eHK(R_{p,\dim R})$.
\end{proof}

\begin{proposition}[Aberbach–Enescu, Section 4, \cite{aberbachenescu2013}]
\label{pr:deformation_class_aci}
Let $d\geq 4$ and $(P,\m,k)$ be a $(d-4)$-dimensional local regular ring of characteristic $p>0$. Let $R = (P[X]/I_2(X))_{\m+(X)}$ where $X$ is a generic $2\times 3$ matrix, and $I_2(X)$ the second Fitting ideal of the matrix $X$. Then $\dim R = d$ and $\eHK(R)> \eHK(R_{p,d})$.
\end{proposition}
\begin{proof}
    Note that $\widehat{R}=S/J$ where 
    \begin{gather*}
        S = K[[x_1, \dots, x_{\dim P}, X]]
    \end{gather*}
    and $J = I_2(X)S$ where $I_2(X)S$ is the ideal generated by the three $2\times 2$ minors of the $3\times 2$ generic matrix $X$ (which has height 2, so $\dim R = \dim P + 4 = d$). Since the variables $x_i$ do not appear in the relations of $S/J$, it follows that $\eHK(S/J) = \eHK(k[[X]]/I_2(X))$. Note that the ring $k[[X]]/I_2(X)$ is isomorphic to the Segre product $S_{2,3}$.
    
    In the case of the Hilbert–Kunz multiplicity, \cite[Theorem 3.3]{etoNotesHilbertKunzMultiplicity2003} yields
    \begin{gather*}
        \eHK(R) = \eHK(k[[X]]/I_2(X))\geq \frac{13}{8}>\eHK(R_{2,4}) = \frac{3}{2} >\eHK(R_{p,d}).
    \end{gather*}
    where the value of $\eHK(R_{2,2m})$ is due to Yoshida \cite{Yo09}—see also \cite[Theorem 3.10]{castilloreyStrong2025}.
\end{proof}
\begin{remark}
    In the case of the F-signature, by \cite[Example 7]{singh2005f}, observing that $d = r+s-1 = 3+2-1 = 2$
    \begin{equation*}
        s(k[[X_{3,2}]]/I_2(X)) = \frac{1}{24}\left(2^4-5\right) = \frac{11}{24}<\frac{1}{2} = s(R_{p,2}).
    \end{equation*}
    A good upper bound for the $F$-signature of the ideal of Pfaffians of a $5\times 5$ matrix $\operatorname{Pf}_4(X)$ would yield \ref{cj:WY_F_signature} for licci ideals via this same argument, provided the base field is $F$-finite, since both $k[[X]]/\operatorname{Pf}_4(X)$ and $k[[X_{3,2}]]/I_2(X)$ are strongly $F$-regular rings.
\end{remark}

\subsection{Licci ideals}
\begin{theorem}[Theorem 4.3, \cite{hunekeStructureLinkage1987}, Corollary 2.3, \cite{ulrichApplicationsUniversalLinkage1987}]
\label{th:structure_of_linkage}
Let $(R,\m,k)$ be a regular local ring and let $I\subset R$ be a licci ideal which is not a complete intersection. Then, there is some $(R,I)\rightsquigarrow_\mathscr{C}(S,J)$ such that $S/J \cong (P[X]/I)_{\m+(X)}$ where either
\begin{enumerate}
\item $X$ is a $5\times 5$ generic antisymmetric matrix, and $I = \operatorname{Pf}_4(X),$ the ideal generated by the maximal Pfaffians of $X$, or
\item $X$ is a generic $2\times 3$ matrix, and $I = I_2(X),$ the second Fitting ideal of $X$.
\end{enumerate}
\end{theorem}
\begin{theorem}
\label{thm:licci_ideals_wy}
    Let $(R,\m,k)$ be a regular local ring of prime characteristic $p>0$ and let $I\subset R$ be a licci ideal (e.g., a Gorenstein grade 3 ideal or a Cohen–Macaulay ideal of codimension 2). Let $d = \dim R/I$. Then,
    \begin{equation*}
        \eHK(R/I)\geq \eHK(R_{p,d}).
    \end{equation*}
\end{theorem}
\begin{proof}
    If $I$ is a complete intersection, then $\eHK(R/I)\geq \eHK(R_{p,d})$ with equality if and only if $R/I$ is an $A_1$ singularity by \ref{cor:wy_complete_intersections}. Assume $I$ is not a complete intersection. Then by Theorem \ref{th:structure_of_linkage}, $(R,I)\rightsquigarrow_\mathscr{C}(S,J)$ where $S/J\cong (P[X]/I)_{\mathfrak{m}+(X)}$ for $P$ a regular local ring and $X$ is either a generic $5 \times 5$ alternating matrix and $I = \textrm{Pf}_4(X)$, or $X$ is a generic $2 \times 3$ matrix and $I = I_2(X),$ and $\eHK(S/J)\geq \eHK(R/I)$ by \ref{cor:ess_def_to_ineq}. By Propositions \ref{pr:deformation_class_gorenstein} and \ref{pr:deformation_class_aci}, $e_{HK}((P[X]/I)_{\mathfrak{m}+(X)}) > e_{HK}(R_{p,d}) $ for every $p > 0$ and $d \geq 2$, so the result follows.
    \end{proof}

\section{Minimal Singularities}

It is natural to ask which other ideals can be shown to satisfy the conjecture through use of essential deformations. One particularly tempting class is that of ideals of minimal multiplicity, as they are known to satisfy the Watanabe-Yoshida conjecture and are governed by well-studied numerical invariants that behave well under essential deformations.  

However, during our work on this project, Karl Schwede informed us of the following example of a local Cohen-Macaulay ring of minimal multiplicity whose localization is not of minimal multiplicity. We now present this example, as we find it interesting and believe it belongs in the literature.

\begin{example}
\label{ex:minimal_multiplicity_does_not_localise}
    Let $K$ be a field of characteristic $0$, $R = k[[x,y,z,w]]/(z^2-xw, zw -x^2y^4, w^2 - xy^4z)$, and $\p = (y,z,w) \subset R.$ Then $R$ is of minimal multiplicity, but $R_\p$ is not of minimal multiplicity.
\end{example}

\begin{proof}
    In this case, $e(R) = 3 = 4 - 2 +1 = \textrm{edim}(R) - \dim(R) + 1$, so $R$ is of minimal multiplicity. However, $\dim(R_\p) = 1, \textrm{edim}(R_\p) = 2,$ and $e(R_\p) = 3$. Thus $e(R_\p) = 3 \neq 2 - 1 + 1  = \textrm{edim}(R_\p) - \dim(R_\p) + 1.$
\end{proof}

Since the minimal multiplicity condition is not preserved under localization, it is not preserved under essential deformations. Thus we cannot mimic the strategy used in the proof of Theorem 4.10 to prove that ideals of minimal multiplicity satisfy the Watanabe-Yoshida conjecture. Fortunately, this obstruction vanishes for ideals whose associated graded ring is geometrically reduced. Using the language of \cite{kollarModuliSingularVarieties1985}, we will refer to such ideals as ideals defining \textit{minimal singularities}. We first prove that the minimal singularity condition is indeed preserved under localization. Then, we show that ideals defining minimal singularities satisfy the Watanabe-Yoshida conjecture, along with every ideal in their even linkage classes. Assume throughout that $k$ is an algebraically closed field.

\begin{definition}[Kollár, Definition 3.4.1] 
    A local $k$-algebra $A$ essentially of finite type is a minimal singularity if it is reduced, Cohen-Macaulay, $e(A) = \textrm{ecodim}(A)  + 1$ and $gr_{m_A}(A)$ is geometrically reduced over $A/\mathfrak{m}_A$.
\end{definition}

\begin{lemma}
\label{lm:essential-deformations-min-singularity}
    If $R/I$ is a minimal singularity and $(R,I) \rightsquigarrow (S,J)$, then $S/J$ is a minimal singularity.
\end{lemma}

\begin{proof}
    It suffices to prove that the minimal singularity property is preserved under localization, generic equivalences, and deformations.

    Since $R$ is essentially of finite type, write $R = A_\q$ where $A = k[x_1,\dots,x_n]/I$ and $\q \in \Spec A$. By \cite[Corollary 3.4.5]{kollarModuliSingularVarieties1985}, $U = \{\q \in \Spec(A)|A_\q \textrm{ is a minimal singularity}\}$ is open in $\Spec A.$ Since $R = A_\q$ is a minimal singularity, $\q \in U$. Let $\p \in \Spec R.$ Take $\mathfrak{P} \in \Spec A$ such that $\mathfrak{P} \subseteq \q$ and $\p = \mathfrak{P}A_\q$. Thus $\q \in U$ and $\mathfrak{P} \subseteq \q$ implies $\mathfrak{P} \in U$. Thus $R_\p \cong (A_\q)_{\mathfrak{P}A_\q}\cong A_\mathfrak{P}$. Thus $R_\p$ is a minimal singularity for any $\p \in \Spec R$.

    Recall that the Cohen-Macaulay property, embedding codimension, and multiplicity are all invariant under Nagata extensions. Set $K = R/\mathfrak{m}R$. Then $gr_{\mathfrak{m}_{R(X)}}R(X) \cong gr_\mathfrak{m}(R)\otimes_K K(X)$. Since geometric reducedness is invariant under field extensions, $R$ is a minimal singularity if and only if $R(X)$ is a minimal singularity.

    Finally, let $x\in\mathfrak{m}_R$ be $R$-regular and assume $R/(x)$ is a minimal singularity. If $x\notin \mathfrak{m}_R^2$, then $R$ is a minimal singularity by \cite[Lemma 3.4.3]{kollarModuliSingularVarieties1985}. Assume $x\in \mathfrak{m}_R^2.$ Thus $\textrm{ecodim}(R/(x)) = \textrm{ecodim}(R) + 1$. Thus $$\textrm{ecodim}(R)+2 = e(R/(x)) \geq \textrm{ord}_{\textrm{m}_R}(x)e(R) \geq 2(\textrm{ecodim(R) + 1)}$$
    by Abhyankar's inequality. Thus $\textrm{ecodim}(R) = 0$ and $R$ is regular.
    \end{proof}

\begin{theorem}
    Let $k$ be an algebraically closed field of characteristic $p > 0$ and $R$ be a regular local $k$-algebra essentially of finite type. Say $J \subset R$ is a Cohen-Macaulay ideal of minimal multiplicity such that $\dim(R/J) \geq 2$, $R/J$ non-regular, and $gr_{\mathfrak{m}_{R/J}}(R/J)$ is geometrically reduced over $k_{R/J}$. Then any ideal in the even linkage class of $J$ satisfies the Watanabe-Yoshida conjecture.
\end{theorem}

\begin{proof}
    Let $I$ be in the even linkage class of $J$. Write $I = I_0 \sim\cdots\sim I_{2n} = J.$ By \cite[Theorem 2.17]{hunekeStructureLinkage1987}, $(R,J),(R,I)\rightsquigarrow (S,L^{2n}(I))$. From the previous lemma, $ (R,J)\rightsquigarrow(S,L^{2n}(I))$ implies $S/L^{2n}(I)$ is a minimal singularity. 
    
    If $I$ is licci, we are done. Assume $I$ is not licci. Since $L^{2n}(I)$ is not a complete intersection, $\textrm{ecodim}(S/L^{2n}(I)) \geq 2$. Since $S/L^{2n}(I)$ is a minimal singularity, it is of minimal multiplicity. Hence $e(S/L^{2n}(I)) = \textrm{ecodim}(S/L^{2n}(I)) + 1 \geq 3.$ Now, we know $\eHK(S/L^{2n}(I)) \geq \frac{e(S/L^{2n}(I))}{2}$. Since $\eHK(R/I) \geq \eHK(S/L^{2n}(I)) \geq \frac{e(S/L^{2n}(I))}{2} \geq \frac{3}{2} = \eHK(Q_{p,2}) \geq \eHK(R_{p,d})$. Equality can only occur when $\dim(R/I) = 2$, in which case the strong Watanabe-Yoshida conjecture is known by \cite{castilloreyStrong2025}. \end{proof}

\begin{corollary}
\label{thm:minimal_singularities_wy}
    Say $k$ is a field of characteristic $p >0$, $R = k[x_1,\dots,x_n]$, and $\mathfrak{m} = (x_1,\dots,x_n)$. Let $J \subset R$ be a homogeneous ideal such that $R/J$ is Cohen-Macaulay, of minimal multiplicity, and geometrically reduced over $k$. Assume $I \subset R$ is an ideal with $\dim(R/I) \geq 2$ such that $I_\mathfrak{m}$ is in the same even complete intersection linkage class as $J_\mathfrak{m}$. Then $I$ satisfies the Watanabe-Yoshida conjecture.
\end{corollary}

\begin{proof}
    Since $R/J$ is standard graded, $gr_{\mathfrak{m}(R/J)_\mathfrak{m}}((R/J)_\mathfrak{m}) \cong R/J$ as $k$-algebras. Thus the tangent cone of $(R/J)_{\mathfrak{m}}$ is geometrically reduced. Since $R/J$ is Cohen-Macaulay and of minimal multiplicity, the same is true of $(R/J)_\mathfrak{m}$. Thus $(R/J)_\mathfrak{m}$ is a minimal singularity in the sense of Kollár. Apply the theorem to get the result.
    \end{proof}

\section{Generic Determinantal Ideals}

In this section, we prove the Watanabe-Yoshida conjecture for any generic determinantal ideal. Our proof relies on a standard argument alongside essential deformations to reduce to the case of $2 \times 2$ minors of a generic matrix. We then complete the proof using Miller and Swanson's combinatorial description of the monomial basis of $k[X]/(I_2(X)+\mathfrak{m}^{[q]})$.

\begin{lemma}
    Assume $2 \leq t \leq \min\{m,n\}$ and $r \geq 1$. Let $k$ be a field, $X = {x_{i,j}}$ a generic $(m+r) \times (n+r)$ matrix, and $Z$ a generic $m \times n$ matrix. Write $p = I_{r+1}(X)$. There exists a Nagata extension $S$ of $R = k[Z]_{(Z)}$ such that 
    \begin{equation*}
        (k[X]_\p,I_{t+r}(X)k[X]_\p) \cong (S,I_t(Z)S).
    \end{equation*}
    The same result holds when $X$ and $Z$ are symmetric matrices.
\end{lemma}
\begin{proof}
    Define $x = x_{m+r,n+r}$. By \cite[Proposition 2.4]{bruns2006determinantal}, 
    \begin{equation*}
        k[X]_x\cong k[Y][x_{m+r,1},\dots,x_{m+r,n+r},x_{1,n+r},\dots ,x_{m+r-1,n+r}]_{x},
    \end{equation*}
    where $Y$ is a generic $(m+r-1)\times (n+r-1)$ matrix. Under this isomorphism, $I_{t+r}(X)k[X]_{x} = I_{t+r-1}(Y)k[X]_x$. Now, since $x \notin \p = I_{r+1}(X)$, we iterate this process $r$ times and localize at $\p$ to get 
    \begin{equation*}
        (k[X]_\p,I_{t+r}(X)k[X]_\p) \cong (S,I_t(Z)S)
    \end{equation*}
    where $S$ is a Nagata extension of $k[Z]_{(Z)}$.

    Now, let $X = {x_{i,j}}$ be a generic symmetric $(m+r) \times (m+r)$ matrix, and $Z$ a generic symmetric $m \times m$ matrix. Notice that the change of variables in \cite[Proposition 2.4]{bruns2006determinantal} preserves symmetric matrices. Thus 
    \begin{equation*}
        k[X]_x \cong k[Y][x_{1,m+r},\dots ,x_{m+r,m+r}]_x
    \end{equation*}
    where $Y$ is a generic symmetric $(m+r-1)\times (m+r-1)$ matrix. 
 
\end{proof}

\begin{lemma}
\label{lm:inequality_determinantal}
    Let $k$ be a field of characteristic $p > 0.$ Write $B_{m,n,t} = (k[X]/I_t(X))_{(X)}$ where $X$ is an $m \times n$ generic matrix, $r \geq 1$, and $2 \leq t \leq \min\{m,n\}$. Then $$e_{HK}(B_{m+r,n+r,t+r}) \geq e_{HK}(B_{m,n,t}).$$ If $k$ is $F$-finite, then $$s(B_{m+r,n+r,t+r})\leq s(B_{m,n,t}).$$

    The same result holds when $X$ and $Z$ are symmetric matrices.
\end{lemma}

\begin{proof}
    Let $X$ be a generic $(m+r) \times (n+r)$ matrix and $Z$ a generic $m \times n$ matrix. Since Hilbert-Kunz multiplicity and F-signature are compatible with localizations and invariant under Nagata extensions, Propositions \ref{pr: f_signature_deformations} (assuming that $k$ is $F$-finite) and \ref{pr: hilbert_kunz_deformations} imply the result. The same argument holds for symmetric matrices.
\end{proof}

\begin{lemma}
    For any prime $p > 0$ and each $d \geq 4,$ $e_{HK}(R_{p,d}) \leq \frac{5}{4}$. This bound is achieved precisely when $p = 2$ and $d = 4.$
\end{lemma}

\begin{proof}
    First, assume $p = 2.$ Then by \cite[Theorem 3.10]{castilloreyStrong2025}, $e_{HK}(Q_{2,2m-1})= 1 + \frac{1}{2^m -1}$ and $e_{HK}(Q_{2,2m})= 1 + \frac{1}{2^m}$. Thus $e_{HK}(Q_{2,4})=1 + \frac{1}{4} = \frac{5}{4}.$ Since $2^{m}-1 < 2^m <2^{m+1} -1$, these values strictly decrease with $m$ (equivalently, with $d$). Thus for any $d \geq 4$, $e_{HK}(Q_{2,d}) \leq \frac{5}{4}$.

    Assume $p > 2$ and $d \geq 4$. By \cite[Lemma 5.2 and Table 3]{castilloreyStrong2025}, $e_{HK}(R_{p,d}) \leq e_{HK}(Q_{p,4}) = \frac{29p^2 + 15}{24p^2 + 12} < \frac{5}{4}$. Thus for any $p > 2$ and $d \geq 4$, $e_{HK}(R_{p,d}) < \frac{5}{4}$.
\end{proof}

\begin{lemma}
    Let $k$ be a field of characteristic $p > 0$, $2 \leq m \leq n$, and $X$ be a generic $m \times n$ matrix. Define $D_{m,n} = (k[X]/I_2(X))_{\mathfrak{m}}$. Then $e_{HK}(D_{m,n}) \geq \frac{4}{3}$.
\end{lemma}

\begin{proof}
     If $m = 2$, $e_{HK}(D_{2,n}) = \frac{n}{2} + \frac{n}{(n+1)!} \geq \frac{4}{3}$ by \cite[Corollary 4.5]{millerHilbertKunzFunctions2013}. Equality occurs precisely when $n = 2.$
    
    Assume $m \geq 3.$ By \cite[Remark 2.5]{millerHilbertKunzFunctions2013}, $k[X]/I_2(X)$ can be identified with $k[z_iy_j|1 \leq i \leq m, 1\leq j\leq n]$. Under this identification, $k[X]/I_2(X)$ has a $k$-basis consisting of monomials of the form $z^\alpha y^\beta$ where $\sum_i \alpha_i = \sum_i\beta_i$. Any such monomial survives modulo $\mathfrak{m}^{[q]}$ when $0 \leq \beta_j < q$ for every $\beta_j$. By \cite[Lemma 3.7]{etoNotesHilbertKunzMultiplicity2003}, there are $\binom{|\beta|+m-1}{m-1}$ possible choices of $\alpha$ for each $\beta \in \{0,\dots,q-1\}^n$. Thus
    
    $$\lambda(D_{m,n}/m^{[q]}) \geq \sum_{\beta \in\{0,\dots,q-1\}^{n}}\binom{|\beta| + m - 1}{m-1} \geq \frac{1}{(m-1)!}\sum_{\beta \in\{0,\dots,q-1 \}^n} |\beta|^{m-1}$$ 

    By Jensen's inequality,

    $$\frac{1}{q^n} \sum_{\beta \in\{0,\dots,q-1 \}^n} |\beta|^{m-1} \geq \Big( \frac{1}{q^n} \sum_{\beta \in\{0,\dots,q-1 \}^n} |\beta|\Big)^{m-1} = \big(\frac{n(q-1)}{2}\big)^{m-1}$$

    To bound $e_{HK}(D_{m,n})$, we take the limit after dividing by $q^{d} =q^{m+n-1}$ to get

    $$e_{HK}(D_{m,n})\geq \frac{(\frac{n}{2})^{m-1}}{(m-1)!}.$$

    When $m = 3$ and $n \geq 4,$ $e_{HK}(D_{3,n})\geq \frac{n^2}{8}\geq 2> \frac{4}{3}$. 

    When $m = n = 3$, $e_{HK}(D_{3,3}) = \frac{39}{20} > \frac{4}{3}$ by \cite[Theorem 3.3]{etoNotesHilbertKunzMultiplicity2003}.

    Assume $m \geq 4$. By assumption, $n \geq m.$ Write $c_m =  \frac{(\frac{m}{2})^{m-1}}{(m-1)!}$. Notice that $c_4 = \frac{4}{3}$ and $c_m$ is increasing, since $\frac{c_{m+1}}{c_{m}} = \frac{1}{2}(1+\frac{1}{m})^{m} >1$. Thus $e_{HK}(D_{m,n}) \geq \frac{4}{3}.$ 
\end{proof}

We now complete the proof of the main result of this section.

\begin{theorem}
    Let $k$ be a field of characteristic $p > 0$, $2 \leq t \leq \min\{m, n\}$, and $X$ be a generic $m \times n$ matrix. Set $A_t(X) =k[X]/I_t(X)$. Then $(A_t(X))_\mathfrak{m}$ satisfies the Watanabe-Yoshida conjecture.
\end{theorem}

\begin{proof}
    Since transposition preserves quotients of generic determinantal ideals, we may assume $m \leq n$. 
    
    First, say $(t,m,n) = (2,2,2)$. Then $(A_2(X_{2\times 2}))_\mathfrak{m} \cong \big(k[x,y,z,w]/(xw-yz)\big)_{(x,y,z,w)}$ whose completion is a three-dimensional non-degenerate split quadric. In this case we have $e_{HK}((A_2(X))_\mathfrak{m}) = \frac{4}{3} = e_{HK}(Q_{p,3})$ by Miller-Swanson, so the desired equality holds.

    Now, say $(t,m,n) \neq (2,2,2)$. Then $d := \dim(A_t(X)) = (t-1)(m+n-t+1) \geq 4.$

    If $t = 2,$ Then $e_{HK}((A_t(X))_\mathfrak{m}) = e_{HK}(B_{m-t+2,n-t+2,2})$. 
    
    If $t \geq 3,$ $e_{HK}((A_t(X))_\mathfrak{m}) \geq e_{HK}(B_{m-t+2,n-t+2,2})$ by Lemma \ref{lm:inequality_determinantal}.

    Thus in every case, $e_{HK}((A_t(X))_\mathfrak{m}) \geq e_{HK}(B_{m-t+2,n-t+2,2}) \geq \frac{4}{3}>\frac{5}{4} \geq e_{HK}(R_{p,d})$ this inequality is strict unless $(t,m,n) = (2,2,2).$ 
    
    Thus any generic determinantal ring satisfies the Watanabe-Yoshida conjecture. 
\end{proof}

\begin{corollary}
\label{cor:determinantal_ideals_wy}
    Let $(R,\mathfrak{m})$ be a regular local ring of characteristic $p > 0$, $2 \leq t \leq \min\{m, n\}$, and $X$ be an $m \times n$ matrix over $R$. Set $A_t(X) =R/I_t(X)$. Assume $A_t(X)$ is nonregular, $\dim(A_t(X)) \geq 2,$ and $\textrm{ht}(I_t(X)) = (m-t+1)(n-t+1)$. Then $A_t(X)$ satisfies the Watanabe-Yoshida conjecture. 
\end{corollary}

\begin{proof}
    By Theorem 3.24, we may assume $A_t(X)$ is not a complete intersection and $d = \dim(A_t(X))\geq 4$. We may also assume all entries of $X$ are contained in $\mathfrak{m}$ after row and column operations and resizing. Let $Y$ be a generic $m \times n$ matrix. Since $\textrm{ht}(I_t(X)) = (m-t+1)(n-t+1)$, the specialization from $Y$ to $X$ is via a regular sequence \cite[5.18a]{bruns2006determinantal}. Thus $e_{HK}(A_t(X)) \geq \frac{4}{3} > \frac{5}{4} \geq e_{HK}(R_{p,d})$.
\end{proof}

\section{Inequality Criteria}

Let $(R,\mathfrak{m})$ be a local ring of characteristic $p$ and dimension $d$. In this section, we first use universal linkage to obtain additional classes whose even linkage classes satisfy the Watanabe-Yoshida conjecture. We then use universal linkage and \cite{aberbachenescu2008} to obtain a new sufficient condition for the quotient of an ideal to satisfy the Watanabe Yoshida conjecture. 

\begin{theorem}[Corollary 3.3, \cite{aberbachenescu2013}]
\label{thm:aberbach_enescu_inequality}
    Let $(R,\mathfrak{m})$ be a Cohen-Macaulay ring of Cohen-Macaulay type $\tau$ and Hilbert-Samuel multiplicity $e = e(R).$ Then $$e_{HK}(R) \geq \frac{e}{e-\tau+1}.$$
\end{theorem}

Let $(S,L^{2n}(I))$ to denote the $2n$-th universal link of $I \subset R$. Recall that $S$ is a Nagata extension of $R$. Following \cite{hunekeStructureLinkage1987}, we say a Noetherian local ring satisfies the condition $(G_4)$ if $R_p$ is Gorenstein for all $p \in \textrm{Spec}(R)$ with $\textrm{ht}(p) \leq 4$.

\begin{theorem}
\label{thm:even_linkage_5}
    Let $(R,\mathfrak{m},k)$ be an excellent regular local ring of characteristic $p > 0$ over an algebraically closed field and let $J \subset R$ be a Cohen-Macaulay ideal. Assume $d = \dim(R/J)\geq 2$ and $e(R/J) \leq 5$, then every ideal $I$ in the even linkage class of $J$ with $R/I$ nonregular satisfies the Watanabe-Yoshida conjecture.
\end{theorem}

\begin{proof}
    If $J$ is licci, we are done by Theorem \ref{thm:licci_ideals_wy}. Assume $J$ is non-licci. Say $I$ is linked to J in $2n$-steps. If $n = 0$, $I = J$ and so we are done by \cite{aberbachenescu2013}. Assume $n > 0$. Since $(R,I),(R,J) \rightsquigarrow (S,L^{2n}(I))$, then $e_{HK}(R/I) \geq e_{HK}(S/L^{2n}(I))$ and $e(S/L^{2n}(I)) \leq e(R/J)\leq 5$. Since $J$ non-licci, $S/L^{2n}(I)$ is a nonregular. Thus $S/L^{2n}(I)$ is a nonregular Cohen–Macaulay ring and $S/L^{2n}(I)$ satisfies the Watanabe–Yoshida conjecture by \cite[Corollary 5.6]{castilloreyStrong2025}. Thus $e_{HK}(R/I)\geq e_{HK}(S/L^{2n}(I)) \geq e_{HK}(R_{p,d})$, where $d = \dim(S/L^{2n}(I))$.
\end{proof}

Before we introduce and prove the main result of this section, we first need to prove the following facts about the Cohen–Macaulay type of $(G_4)$ ideals.

\begin{proposition}
\label{pr:cm_type_inequality}
    Let $(R,\mathfrak{m})$ be a regular local ring and $I \subsetneq R$ a perfect ideal of height $h$. Take $n \geq 1$ such that $L^{2n}(I) \neq S$. Then $\tau(R/I) \geq \tau(S/L^{2}(I))\geq \dots\geq \tau(S/L^{2n}(I))$.
\end{proposition}

\begin{proof}
    By construction, $IS$ and $L^{2n}(I)$ are minimally evenly linked in $S$. Thus, there exist complete intersections $C_0,\dots,C_{2n-1}\subsetneq S$ such that 
    \begin{equation*}
        IS =J_0 \sim_{C_0} J_1 \sim_{C_1}\cdots \sim_{C_{2n-1}} J_{2n} = L^{2n}(I).
    \end{equation*}

    For any $0 \leq i \leq 2n - 2$, $\omega_{S/J_i} \cong J_{i+1}/C_i$ and $\omega_{S/J_{i+2}} \cong J_{i+1}/C_{i+1}$. We know $\tau(S/J_i) = \mu_S(J_{i+1}/C_i) \geq \mu_S(J_{i+1}) - h$. Since $J_{i+1}$ is minimally linked to $J_{i+2}$ via $C_{i+1}$, $C_{i+1}$ is generated by $h$ minimal generators of $J_{i+1}$. Thus, 
    \begin{equation*}
        \tau(S/J_{i+2}) = \mu_S(J_{i+1}/C_{i+1}) = \mu_S(J_{i+1}) -h,
    \end{equation*}
    which implies that, 
    \begin{equation*}
        \tau(S/J_i) = \mu_S(J_{i+1}/C_i) \geq \mu_S(J_{i+1}) - h = \mu_S(J_{i+1}/C_{i+1}) = \tau(S/J_{i+2}).
    \end{equation*}
    Finally, since Nagata extensions preserve Cohen-Macaulay type \cite[Proposition 1.2.16]{brunsherzog1998}, then $\tau(S/IS) = \tau(R/I).$ Thus $\tau(R/I) \geq \tau(S/L^{2}(I))\geq \dots\geq \tau(S/L^{2n}(I))$.
\end{proof}

\begin{corollary}
    Let $(R,\mathfrak{m})$ be a regular local ring and $I \subsetneq R$ a perfect ideal that is generically a complete intersection. If $R/I$ satisfies $(G_4)$, then $\tau(S/L^{2n}(I)) = \tau(R/I)$ for every $n \geq 1$ with $L^{2n}(I) \neq S$.
\end{corollary}

\begin{proof}
    Note that the hypotheses are preserved under Nagata extensions. Since $R/I$ is $(G_4)$, $\tau(S/L^{2n}(I)) \geq \tau(R/I)$ by \cite[Corollary 3.1]{huneke1988minimal}. Apply Proposition \ref{pr:cm_type_inequality} to get $\tau(R/I) \geq \tau(S/L^{2n}(I))$. The result follows.
\end{proof}

Say $A = R/I$ is a non-Gorenstein Cohen-Macaulay ring. Define $\rho(A) := \frac{e(A)}{\tau(A)-1}$, where $\tau(A)$ denotes the Cohen-Macaulay type of $A$. Since $A$ is non-Gorenstein, $2 \leq \tau(A) \leq e(A) - 1$ implies $\rho(A) > 1.$ Additionally, $\frac{e(A)}{e(A)-\tau(A)+1} = \frac{\rho(A)}{\rho(A) - 1}$ since $e(A) = \rho(A)(\tau(A) - 1)$.

\begin{theorem}
    Let $(R,\mathfrak{m},k)$ be an excellent regular local ring of characteristic $p > 0$ and let $I \subseteq R$ be a perfect ideal of height $g \geq 3.$ Assume $I$ is generically a complete interection, $R/I$ is ($G_4$), and $A = R/I$ is non-Gorenstein. Then, every $J \subseteq R$ in the even complete intersection linkage class of $I$ satisfies 
    \begin{equation*}
        e_{HK}(R/J) \geq \frac{\rho(R/I)}{\rho(R/I) - 1}
    \end{equation*}
    and for any $2n$-th universal link $L^{2n}(I)$, $\rho(S/L^{2n}(I)) \leq \rho(R/I).$
\end{theorem}

\begin{proof}
    Say $I$ is linked to $J$ in $2n$ steps. Thus $(S,L^{2n}(I))$ is essentially a deformation of $(R,J)$ and $(R,I)$. Thus $e_{HK}(R/J) \geq e_{HK}(S/L^{2n}(I))$ and $e(R/I) \geq e(S/L^{2n}(I))$. Since $R/I$ is ($G_4$), we have $\tau(S/L^{2n}(I)) = \tau(R/I)$ and so 
    \begin{equation*}
        e_{HK}(S/L^{2n}(I)) \geq \frac{e(S/L^{2n}(I))}{e(S/L^{2n}(I))-\tau(R/I) + 1}
    \end{equation*}
    by Theorem \ref{thm:aberbach_enescu_inequality}. Now, $f(x) = \frac{x}{x-\tau+1}$ is decreasing when $x > \tau-1$, thus since $e(S/L^{2n}(I)) \leq e(R/I)$, then
    \begin{equation*}
        \frac{e(S/L^{2n}(I))}{e(S/L^{2n}(I))-\tau(R/I)+1}\geq \frac{e(R/I)}{e(R/I) - \tau(R/I) + 1} = \frac{\rho(R/I)}{\rho(R/I) - 1}.
    \end{equation*}

    Note that since $\tau(S/L^{2n}(I)) = \tau(R/I),$ and $e(S/L^{2n}(I)) \leq e(R/I)$, 
    \begin{equation*}
        \rho(S/L^{2n}(I)) = \frac{e(S/L^{2n}(I))}{\tau(S/L^{2n}(I)) - 1}= \frac{e(S/L^{2n}(I))}{\tau(R/I) - 1} \leq \frac{e(R/I)}{\tau(R/I) - 1} = \rho(R/I).
    \end{equation*}
\end{proof}
\begin{notation}
\label{not:b_pd}
    From now on, we will write $b_{p,d} := \eHK(R_{p,d})$ and
    \begin{equation*}
        q_d := \begin{cases}
    2^m -1 \textrm{ if } d= 2m -1,\\
    2^m \textrm{ if } d = 2m.
\end{cases}
    \end{equation*}
\end{notation}
\begin{theorem}
\label{thm:even_lc}
    Let $(R,\mathfrak{m},k)$ be an excellent regular local ring of characteristic $p > 0$ and let $I \subset R$ be a perfect ideal of height $g \geq 3$. Assume $I$ is generically a complete intersection, $R/I$ is ($G_4$), and $A = R/I$ is non-Gorenstein with $d = \dim(R/I).$ Then if $\rho(R/I) < \frac{b_{p,d}}{b_{p,d}-1}$, then every ideal in the even linkage class of $I$ satisfies the Watanabe–Yoshida conjecture.
\end{theorem}
\begin{proof}
    Say $J$ is in the even linkage class of $I$. We know that $e_{HK}(R/J) \geq \frac{\rho(R/I)}{\rho(R/I) - 1}$ and $\frac{x}{x-1}$ is decreasing. Thus since $\rho(R/I) < \frac{b_{p,d}}{b_{p,d}-1}$, we have 
    \begin{equation*}
        \frac{\rho(R/I)}{\rho(R/I)-1} > \frac{\frac{b_{p,d}}{b_{p,d}-1}}{\frac{b_{p,d}}{b_{p,d}-1}-1}=b_{p,d} = e_{HK}(R_{p,d})
    \end{equation*}
    In particular, $J$ satisfies the Watanabe-Yoshida conjecture.
\end{proof}
\begin{corollary}
\label{cor:even_linkage_class_G4}
    Let $(R,\mathfrak{m},k)$ be an excellent regular local ring of characteristic $p > 0$ and let $I \subseteq R$ be a perfect ideal of height $g \geq 3.$ Assume $I$ is generically a complete intersection, $R/I$ is ($G_4$), and $A = R/I$ is non-Gorenstein and $d = \dim(R/I)$. If $e(R/I) < (q_d+1)(\tau(R/I)-1)$, then $I$ satisfies the Watanabe-Yoshida conjecture.
    
    Additionally, every ideal in the even linkage class of $I$ satisfies the Watanabe-Yoshida conjecture.
\end{corollary}

\begin{proof}
    By Theorem \ref{th:quadrics_decreasing},
    \begin{equation*}
        b_{p,d} = e_{HK}(R_{p,d})\leq e_{HK}(Q_{2,d})= \frac{q_d+1}{q_d}= 1 + \frac{1}{q_d}.
    \end{equation*}
    Since $\frac{x}{x-1}$ is decreasing on $(1,\infty)$, $\frac{b_{p,d}}{b_{p,d}-1}\geq q_d+1$. Thus by assumption $\rho(R/I) < q_d + 1 \leq \frac{b_{p,d}}{b_{p,d}-1}$. Thus by Theorem \ref{thm:even_lc}, any ideal in the even linkage class of $I$ satisfies the Watanabe–Yoshida conjecture.
\end{proof}

\section{Examples}

We now demonstrate examples of entire even linkage classes that satisfy the Watanabe-Yoshida conjecture by Corollary \ref{cor:even_linkage_class_G4}. Throughout this section, we work in characteristic $p > 0$.

\begin{example}
    Let $X$ be a generic $m \times n$ matrix with $2 \leq m \leq n$ and $R = k[X]$. Then every ideal in the even linkage class of $I = I_m(X)$ satisfies the Watanabe-Yoshida conjecture.
\end{example}

\begin{proof}
    First, notice that when $n = m$, $I_m(X) = (\det(X))$, which is trivially a complete intersection and thus satisfies the Watanabe-Yoshida conjecture by Theorem 4.10. Next, when $n = m + 1$, $\textrm{ht}(I_\mathfrak{m}(X)) = 2$ and $I$ is perfect by the Eagon-Northcott complex. Since $I_\mathfrak{m}(X)$ is a perfect ideal of height $2$, it is licci. Thus $I$ satisfies the Watanabe-Yoshida conjecture by Theorem \ref{thm:licci_ideals_wy}.

    Assume $n \geq m + 2.$ Then $I = I_m(X)$ is perfect and generically a complete intersection. Now notice $d = \dim(R/I) = (m - 1)(n+1), e(R/I) = \frac{\binom{n}{m-1}}{\binom{m-1}{m-1}} = \binom{n}{m-1},$ and $\tau(R/I)= \prod^{m-1}_{i=1}\frac{n-i}{m-i} = \binom{n-1}{m-1}.$ Notice that $R/I$ is non-Gorenstein since $n \geq m +2$ implies $\tau(R/I)\geq 2$. We now prove that $e(R/I) < (q_d+1)(\tau(R/I) - 1),$ for $q_d$ as in Notation \ref{not:b_pd}.
    
    We now show that $e(R/I) < (q_d+1)(\tau(R/I) - 1)$. First, if $m \geq 3$, then $e(R/I) = \binom{n}{m-1}< \sum_{i=0}^{n}\binom{n}{i} = 2^n$. Note $q_d + 1 \geq 2^{\lfloor\frac{d}{2}\rfloor}$ Thus $e(R/I) < 2^n < q_d + 1$. Finally, since $\tau(R/I) \geq 2$, $e(R/I) < (q_d +1)(\tau(R/I) -1)$.

    Finally, we now prove that $R/I$ is $(G_4)$. By \cite{ficarraCanonicalTraceDeterminantal2024}, the non-Gorenstein locus of $R/I$ is $V(I_{m-1}(X)(R/I))$. Now, 
    \begin{equation*}
        \textrm{ht}_{R/I}(I_{m-1}(X)(R/I)) = 2(n-m+2) - (n-m+1) = n - m + 3.
    \end{equation*}
    Thus $\textrm{ht}_{R/I}(p) < n - m + 3$ implies $(R/I)_p$ Gorenstein. Thus since $n \geq m + 2$ and $n - m + 3 \geq 5$, $R/I$ satisfies $(G_4)$. Thus by Corollary \ref{cor:even_linkage_class_G4}, every ideal in the even linkage class of $I$ satisfies the Watanabe-Yoshida conjecture.\end{proof}

\begin{example}
    Let $X$ be a generic $m \times n$ matrix with $2 \leq t \leq m < n$ and $R = k[X]$ where $\textrm{char}(k) > 0$. Assume $(m-t+1)(n-t+1)\geq 3, m+n-2t+3 \geq 5$, and
    \begin{equation*}
        \prod_{j=0}^{m-t}\frac{\binom{n+j}{t-1}}{\binom{t-1+j}{t-1}} < (q_d +1)\left(\prod_{i=1}^{t-1}\frac{\binom{n-i}{m-t+1}}{\binom{m-i}{m-t+1}}-1\right).
    \end{equation*}
    Then every ideal in the even linkage class of $I = I_t(X)$ satisfies the Watanabe-Yoshida conjecture.
\end{example}

    \begin{proof}
        First, $I$ is perfect since it is a Cohen-Macaulay domain. Since $R$ is regular and $I$ is prime, $I$ is generically a complete intersection. By the assumption, $\textrm{ht}(I) \geq 3$ and since the non-Gorenstein locus of $R/I$ has height $m + n - 2t + 3 \geq 5$, $R/I$ is $(G_4)$. Finally, plug in the value of each of the list invariants to see that the conditions of Corollary \ref{cor:even_linkage_class_G4} are satisfied. Thus, by Corollary \ref{cor:even_linkage_class_G4}, every ideal in the even linkage class of $I$ satisfies the Watanabe-Yoshida conjecture.
    \end{proof}

\begin{example}
    Let $X$ be a generic $3 \times n$ matrix where $n \geq 4$ and $R = k[X]$. Then every ideal in the even linkage class of $I = I_{2}(X_{3 \times n})$ satisfies the Watanabe-Yoshida conjecture.
\end{example}
    
\begin{proof}
    In this case, $\dim(R/I) = n + 2$,  $e(R/I) = \binom{n+1}{2} = \frac{n(n+1)}{2}$, and $\tau(R/I) = \binom{n-1}{2} = \frac{(n-1)(n-2)}{2}$. Thus, $\tau(R/I) - 1 = \frac{(n-1)(n-2)-2}{2} = \frac{n(n-3)}{2}$ which implies $\frac{e(R/I)}{\tau(R/I)-1}=\frac{n+1}{n-3}\leq 5.$ Since $n \geq 4,$ $q_d\geq q_6=8$. Thus $q_d + 1\geq 9 > 5 \geq \frac{e(R/I)}{\tau(R/I)-1}$. Thus $e(R/I) < (q_d +1)(\tau(R/I) - 1).$
    
    Since $R/I$ is prime, it is generically a complete intersection. By \cite{ficarraCanonicalTraceDeterminantal2024}, the non-Gorenstein locus of $R/I$ is $V(I_1(X))$ and $\textrm{ht}_{R/I}(I_1(X) (R/I)) = \textrm{ht}_{R/I}(m_{R/I}) = n + 2 \geq 6$. $R/I$ satisfies $(G_4)$. Therefore, $R/I$ satisfies the Watanabe-Yoshida conjecture by Corollary \ref{cor:even_linkage_class_G4}.
\end{proof}

\begin{example}
    Let $2 \leq t < m$. There exists an integer $N$ such that for every $n \geq N,$ $I = I_t(X)\subset k[X_{m\times n}]$ satisfies the Watanabe-Yoshida conjecture, where $X_{m \times n}$ is a generic $m \times n$ matrix. Then every ideal in the even linkage class of $I$ satisfies the Watanabe-Yoshida conjecture.
\end{example}

\begin{proof}
    First, notice that 
    \begin{equation*}
        \frac{e(k[X_{m \times n}]/I_t(X_{m \times n}))}{\tau(k[X_{m \times n}]/I_t(X_{m \times n}))} = \prod_{i = 0}^{t-2}\prod_{j = 0}^{m-t}\frac{n + j - i}{n - j - i - 1}.
    \end{equation*}
    Since $f(x) = \frac{x + j - a}{x - j - a - 1}$ is a decreasing function with respect to $x$, $\frac{e(k[X]/I_t(X_{m\times n}))}{\tau(k[X]/I_t(X_{m \times n}))}$ is a decreasing function with respect to $n$. Since $\tau(k[X]/I_t(X_{m\times n}))$ is an increasing function with respect to $n$, $\rho_{m,n,t} = \frac{e(k[X]/I_t(X_{m\times n}))}{\tau(k[X]/I_t(X_{m \times n}))-1}$ is a strictly decreasing function with respect to $n$. Finally, notice that $d_m = (t-1)(m+n-t+1)$ is an increasing function with respect to $n$. Thus, since $q_d$ diverges, there exists such an $N$ for any fixed $m$ and $t$.
\end{proof}

\begin{example}
    Let $X$ be a generic $m \times n$ matrix with $n > m$. If $m \geq 3$, then every ideal in the even linkage class of $I = I_{m-1}(X)$ satisfies the Watanabe-Yoshida conjecture. If $m \geq 4,$ then every ideal in the even linkage class of $I = I_{m-2}$ satisfies the Watanabe-Yoshida conjecture. If $m \geq 5$, then every ideal in the even linkage class of $I = I_{m-3}(X)$ satisfies the Watanabe-Yoshida conjecture.
\end{example}

\begin{proof}
    Our goal is to show that Corollary \ref{cor:even_linkage_class_G4} applies. First, note that for $s\in \{1,2,3\}$, $I_{m-s}(X)$ is perfect and generically a complete intersection of height at least $6$. It also satisfies the $(G_4)$ condition since the non-Gorenstein locus has codimension $m + n - 2t + 3 = n - m + 2s + 3 \geq 2s + 4 \geq 6$. $R/I_{m-s}(X)$ is non-Gorenstein since its Cohen-Macaulay type is $>1$.
    
    We now need only show $\rho_{m,n,t} = \frac{e(k[X_{m\times n}]/I_t(X))}{\tau(k[X_{m\times n}]/I_t(X))-1} < q_d + 1$, where $d = (t-1)(m+n -t + 1)$. Fix integers $m$ and $t$. Since $\rho_{m,n,t}$ is a decreasing function with respect to $n$, but $d = (t - 1)(m+n-t+1)$ and $q_d$ are increasing functions with respect to $n$, the difference between $\rho_{m,n,t}$ and $q_d + 1$ is largest when $n = m+1$. Thus we may assume without loss of generality that $n = m + 1$. Fix $s \in \{1,2,3\},$. For each $m \geq s + 2,$ put $t = m - s$ and define $A_m = k[X_{m\times(m+1)}]/I_{m-s}(X)$, $e_m := e(A_m), \tau_m := \tau(A_m),$ and $d_m := \dim(A_m).$ Note that since $d_m$ is even for every $m$, $q_{d_m} = 2^{\frac{d_m}{2}}$. We now prove that for every $s\in \{1,2,3\}$, $e_m < (q_{d_m}+1)(\tau_m-1)$. We explicitly check small values of $m$, and then use the slow growth rate of multiplicity relative to $q_d$ to prove the inequality for all $m$.

    \textbf{Case one:} $s = 1$. Notice that $\frac{e_{m+1}}{e_m} = \frac{(m+2)(m+3)}{m(m-1)}$.
    
    If $m = 3$, then $d = 6$, $e(R/I) = 10$, and $\tau(R/I) = 3$. Thus we are done since $10 <9(3-1) = 18.$ 
    
    If $m = 4$, then $d = 14, e(R/I) = 50$, and $q_{14} =128.$ Thus we are done since $e_m < q_{d_m} \leq (q_{d_m}+1)(\tau_{m} - 1).$
    
    If $m \geq 4$, then,
    \begin{equation*}
        \frac{e_{m+1}}{e_m}=\frac{(m+2)(m+3)}{m(m-1)}< 2^{m+1}=2^{\frac{d_{m+1}-d_m}{2}} = \frac{q_{d_{m+1}}}{q_{d_m}}.
    \end{equation*}
    Thus if $e_m < q_{d_m},$ then $e_{m+1} < q_{d_{m+1}}$. Thus $e_m < q_{d_m}$ for all $m \geq 4$ and so $e_m < (q_{d_m}+1)(\tau_m-1)$ for all $m \geq 4$.

    \textbf{Case two:} $s = 2.$ If $m = 4$, then $d_m = 8, e_m = 35,$ and $\tau_m = 4.$ Thus $e_m < (q_{d_m}+1)(\tau_m-1)$ since $35 < 17(4-1) = 51.$

    If $m = 5,$ then $d_m = 18, e_m = 490 < 512 = q_{d_m}$. Thus, we are done since 
    \begin{equation*}
        e_m < q_{d_m} \leq (q_{d_m}+1)(\tau_{m} - 1).
    \end{equation*}
    
    If $m \geq 5$, $\frac{e_{m+1}}{e_m} = \frac{(m+2)(m+3)(m+4)}{m(m-1)(m-2)}$. Notice that this is a decreasing function with respect to $m$, and $\frac{e_6}{e_5} = \frac{42}{5}< 2^6.$ Therefore $\frac{e_{m+1}}{e_m} < 2^{m+1} = \frac{q_{d_{m+1}}}{q_{d_m}}$ which implies $e_m < q_{d_m}$. Thus we are done since $e_m < q_{d_m} \leq (q_{d_m}+1)(\tau_{m} - 1).$

    \textbf{Case three:} $s = 3$. If $m = 5,$ then $d_m = 10, e_m = 126,$ and $\tau_m = 5.$ Thus $e_m < (q_{d_m}+1)(\tau_m-1)$ since $126 < 33(5-1) = 132.$ 

    If $m = 6,$ then $d_m = 22, e_m = 5292,$ and $\tau_m = 15.$ Thus $e_m < (q_{d_m}+1)(\tau_m-1)$ since $5292<2049(15-1).$

    If $m = 7,$ then $d_m = 36, e_m = 116424 < 262144 = q_{d_m}$. Thus, we are done since 
    \begin{equation*}
        e_m < q_{d_m} \leq (q_{d_m}+1)(\tau_{m} - 1).
    \end{equation*}

    Finally, if $m \geq 7,$ $\frac{e_{m+1}}{e_m} = \frac{(m+2)(m+3)(m+4)(m+5)}{m(m-1)(m-2)(m-3)}$. Notice that this is a decreasing function with respect to $m$, and $\frac{e_8}{e_7} =\frac{99}{7}< 15 < 2^8.$ Therefore $\frac{e_{m+1}}{e_m} < 2^{m+1} = \frac{q_{d_{m+1}}}{q_{d_m}}$ which implies $e_m < q_{d_m}$. Thus we are done since $e_m < q_{d_m} \leq (q_{d_m}+1)(\tau_{m} - 1).$

    Thus the required inequality holds in all cases, and the result follows by Corollary \ref{cor:even_linkage_class_G4}.
    \end{proof}

\bibliographystyle{alpha}
\bibliography{refs}
\end{document}